\documentclass[12pt]{amsart}
\usepackage{amssymb}
\usepackage{xcolor}
\usepackage{yhmath}

\renewcommand{\(}{\left(}
\renewcommand{\)}{\right)}
\renewcommand{\[}{\left[}
\renewcommand{\]}{\right]}
\newcommand{\<}{\langle}
\renewcommand{\>}{\rangle}
\newcommand{\x}{\times}
\renewcommand{\bar}{\overline}
\newcommand{\abs}[1]{\left\lvert#1\right\rvert}
\newcommand{\norm}[1]{\left\lVert#1\right\rVert}
\newcommand{\st}{\:|\:}

\newcommand{\C}{{\mathbb{C}}}
\newcommand{\R}{{\mathbb{R}}}
\newcommand{\Z}{{\mathbb{Z}}}

\newcommand{\N}{{\mathbb{N}}}
\newcommand{\F}{{\mathbb{F}}}

\newcommand{\e}{\varepsilon}
\renewcommand{\phi}{\varphi}
\newcommand{\p}{\rho}

\renewcommand{\Re}{{\mathrm{Re}\,}}
\renewcommand{\Im}{{\mathrm{Im}\,}}

\renewcommand{\H}{{\mathcal{H}}}
\newcommand{\BH}{{\mathcal{B}}(\H)}

\theoremstyle{plain}
\newtheorem{thm}{Theorem}[section]
\newtheorem{lem}[thm]{Lemma}

\newtheorem{cor}[thm]{Corollary}

\newtheorem{ques}[thm]{Question}

\theoremstyle{definition}

\theoremstyle{remark}
\newtheorem{rem}[thm]{Remark}

\title{Hermite expansions and Hardy's theorem II: several variables}

\author[Manish Chaurasia]{Manish Chaurasia}
\address{Manish Chaurasia, Department of Mathematics,
Visvesvaraya National Institute of Technology,
Nagpur 440~010, India}
\email{manish2700c@gmail.com}
\author[Mansi Mishra]{Mansi Mishra}
\address{Mansi Mishra, Department of Mathematics,
Indian Institute of Science, Bengaluru 560~012, India}
\email{mansimishra1312@gmail.com}
\author[M.~K.~Vemuri]{M.~K.~Vemuri}
\address{M.~K.~Vemuri, Department of Mathematical Sciences,
Indian Institute of Technology (BHU), Varanasi 221~005, India}
\email{mkvemuri.mat@itbhu.ac.in}

\dedicatory{In memory of Dr.~V.~L.~N.~Sarma, on the centenary of his birth.}

\begin{document}

\begin{abstract}
If a function of one variable and its Fourier transform are dominated by
a Gaussian of large variance, the sharp decay rate of the Hermite
coefficients is known.  We give an analogous estimate for functions of
several variables.  Also a Gaussian estimate for the orbit
of the function under the Hermite semigroup (and in particular for
the partial Fourier transforms of the function) is obtained.
\end{abstract}

\maketitle


\section{Introduction}\label{S:intro}

If $f \in L^1(\R^n)$, the {\em Fourier transform} of $f$ is defined by
\begin{equation*}
\hat f(y) = (2\pi)^{-n/2} \int f(x) e^{-iy\cdot x} \, dx.
\end{equation*}
Let $g_a(x) = e^{-a\abs{x}^2/2}$ for $x\in\R^n$, and
\begin{equation*}
E(a) = \left\{ f \in L^1(\R^n) \st
\abs{f} \le C g_a \text{ and } \abs{\hat f} \le C g_a
\quad\text{for some $C \in \R$} \right\}.
\end{equation*}
In 1933, Hardy \cite{Hardy} proved\footnote{Hardy stated and proved his
result in one variable, but his proof has been extended to several variables
by others.}
that the dimension of $E(a)$ is
$0$, $1$ or $\infty$ according as $a>1$, $a=1$ or $a<1$;
he showed that if $a < 1$ then all finite linear combinations of Hermite
functions belong to $E(a)$.
Let $\phi_k$ denote the $k$-th normalized Hermite function on $\R$.
In 2008, the third author \cite{heht} improved the last part of this trichotomy
when $n=1$, by showing that if
$a\in (0,1)$ and $f\in E(a)$ then
\begin{equation}\label{E:heht-exponential-decay}
(f,\phi_k) = O(k^{-1/4}\mu^{k/4}), \qquad \mu=\frac{1-a}{1+a},
\end{equation}
and that this estimate is sharp.
The proof in \cite{heht} uses the Phragm\'en-Lindel\"of principle, and is
similar to the proof of Hardy's theorem in \cite{Hardy}.
It is easy to see that equation \eqref{E:heht-exponential-decay} leads
to the one-dimensional Hardy theorem when $a\to 1^-$ (see \cite{heht}
for details).

If $\alpha=(\alpha_1,\dots,\alpha_n)\in(\N\cup\{0\})^n$ is a multi-index,
let $\abs{\alpha}=\alpha_1+\cdots+\alpha_n$.  The multivariate Hermite
function $\Phi_\alpha$ is defined by
$\Phi_\alpha(x_1, \dots, x_n)=\phi_1(x_1)\cdots\phi_n(x_n)$, and the
Hermite projection $P_k:L^2(\R^n)\to L^2(\R^n)$ is defined by
\begin{equation*}
P_k(f)=\sum_{\abs{\alpha}=k}\<f,\Phi_\alpha\> \Phi_\alpha.
\end{equation*}

In 2010, Garg and Thangavelu \cite{Garg-Thangavelu-2010} extended Vemuri's
result to $\R^n$ in two different ways.  Firstly, they showed that if
$a\in (0,1)$, and $f\in E(a)$ then
\begin{equation}\label{E:GTE1}
\norm{P_k(f)}_2 = O\(k^{\(\frac{n-1}{2}\)}\(\frac{2-a}{2+a}\)^{k/4}\).
\end{equation}
Secondly, they showed that if in addition $f$ is assumed to be
$\operatorname{O}(n,\R)$-finite, then
\begin{equation}\label{E:GTE2}
\norm{P_k(f)}_2 = O\(k^{\(\frac{n-2}{4}\)}\(\frac{1-a}{1+a}\)^{k/4}\).
\end{equation}
The estimate (\ref{E:GTE1}) is not sharp, and does not lead
to Hardy's theorem as $a\to 1^-$.  The estimate (\ref{E:GTE2}) is sharp
(see \cite{heht}), and Garg and Thangavelu conjectured that it holds without
the assumption of $\operatorname{O}(n,\R)$-finiteness.

In this work, we prove an estimate which is considerably stronger than
(\ref{E:GTE1}) and slightly weaker than (\ref{E:GTE2}),
but without the assumption of $\operatorname{O}(n,\R)$-finiteness.  Our
estimate does lead to Hardy's theorem when $a\to 1^-$.

\begin{thm}\label{T:exponential-decay}
If $a\in (0,1)$ and $f\in E(a)$ then
\begin{equation*}
\norm{P_k(f)}_2=O\((\log k)^{1/2} k^{\(\frac{2n-3}{4}\)}\(\frac{1-a}{1+a}\)^{k/4}\).
\end{equation*}
\end{thm}

We will prove this theorem in Section \ref{S:hermite}.  
In Section \ref{S:coefficients}, we prove the following two theorems
which give exponential decay estimates for the individual Hermite
coefficients.
\begin{thm}\label{T:crude-estimate}
If $a\in (0,1)$ and $f\in E(a)$ then
\begin{equation*}
\< f, \Phi_{\alpha} \> = O\(\prod_{j=1}^n\alpha_j^{1/4}
\(\frac{1-a}{1+a}\)^{\abs{\alpha}/4}\).
\end{equation*}
\end{thm}
When $n=2$, we are able to improve Theorem \ref{T:crude-estimate} as follows.
\begin{thm}\label{T:coefficients}
Let $a\in (0,1)$ and $f\in E(a)$.
If $\beta_1,\beta_2 \in \N\cup\{0\}$ and $\beta_1\neq\beta_2$, then
\begin{equation*}
\< f, \Phi_{k\beta} \> = 
O\[\(\(\frac{1-a}{1+a}\)^{\abs{\beta}}\)^{k/4}\],\qquad k\in \N,
\end{equation*}
and, if $\beta_1 = \beta_2$, then
\begin{equation*}
\< f, \Phi_{k\beta} \> = 
O\[\log k\(\(\frac{1-a}{1+a}\)^{\abs{\beta}}\)^{k/4}\],\qquad k\in \N.
\end{equation*}
\end{thm}
One could conceivably prove an analog of Theorem \ref{T:coefficients} in higher
dimensions
but both the statement and the proof are more complicated and not particularly
edifying.

The proofs of Theorem \ref{T:exponential-decay}, Theorem \ref{T:crude-estimate}
and Theorem \ref{T:coefficients}
are based on a Gaussian bound of the Bargmann transform given in
Section \ref{S:bargmann}.

In Section \ref{S:confinement}, we use Theorem \ref{T:crude-estimate}
to give a Gaussian bound on the generalized Hermite semigroup.
Let $p:\operatorname{Mp}(2n,\R)\to \operatorname{Sp}(2n,\R)$ denote the
double covering map from the metaplectic group to the symplectic group,
and let $\omega:\operatorname{Mp}(2n,\R)\to\BH$ denote the metaplectic
representation.  Let
$\widetilde{\operatorname{U}(n)}=p^{-1}(\operatorname{U}(n))$.
We call $\omega(\widetilde{\operatorname{U}(n)})$ the generalized
Hermite semigroup.
\begin{thm}\label{T:confinement-intro}
If $\psi\in E(\tanh 2\gamma)$ and $\delta<\gamma$, then for all
$T\in\widetilde{\operatorname{U}(n)}$, we have
\begin{equation}\label{E:confinement}
\omega(T)\psi \in E(\tanh \delta).
\end{equation}
\end{thm}
Since the partial Fourier transforms belong to the generalized
Hermite semigroup,
Theorem \ref{T:confinement-intro} gives an unexpected Gaussian bound on
the partial Fourier transforms of elements of $E(a)$.

The third author proved Theorem \ref{T:confinement-intro} in one
dimension and conjectured that equation \eqref{E:confinement} holds even
when $\delta=\gamma$ (see \cite{heht}).
Recently, Radchenko and Ramos \cite{Ramos} proved this conjecture
(see also \cite{KLR}). Their proof is based on a delicate application of the
Plancherel-Rotach estimates, and needs the full strength of the estimate
\eqref{E:heht-exponential-decay}. Also, the results of \cite{KLR} imply
that equation \eqref{E:confinement} holds with $\delta=\gamma$ for
almost all $T\in \widetilde{\operatorname{U}(n)}$.

\section{Gaussian bound on the Bargmann transform}\label{S:bargmann}

If $w\in\C^n$, and $w=u+iv$ where $u,v\in\R^n$, then we will write
$\Re(w)=u$ and $\Im(w)=v$.  We will regard $\R^n$ as the subset 
$\{w\in\C^n\st \Im(w)=0\}$ of $\C^n$.  Also, we will write
\begin{equation*}
w^2=w_1^2+\cdots+w_n^2, \quad\text{and}\quad
\norm{w}^2=\abs{w_1}^2+\cdots+\abs{w_n}^2.
\end{equation*}

When $\C^n$ is identified with $\R^{2n}$ as a real vector space, the real
part of the Hermitian inner product on $\C^n$ gives an inner product on
$\R^{2n}$.  In the sequel, orthogonal complements will always be with
respect to this real inner product.

Recall that the Fock space $\F_n$ is the Hilbert space consisting
of entire functions on $\C^n$ which are square integrable with respect
to the measure $(4\pi)^{-n/2} e^{-\frac12\norm{w}^2}\,\abs{dw}$, and
if $F\in \F_n$, then the Fock space norm of $F$ is given by
\begin{equation*}
\norm{F}_{\F_n}^2= \frac{1}{(4\pi)^{n/2}} 
\int_{\C^n}\abs{F(w)}^2e^{-\frac12\norm{w}^2}\,\abs{dw}.
\end{equation*}

The {\em Bargmann transform} is the isometric isomorphism from
$L^2(\R^n)$ to $\F_n$ given by
\begin{equation*}
(\mathcal{B}f)(w)=\pi^{-n/2}e^{-w^2/4}\int_{\R^n} f(x) e^{-x^2/2} e^{w\cdot x} \,dx.
\end{equation*}

It is easy to see that for all $w\in\C^n$,
\begin{equation}\label{E:bargmann-fourier}
(\mathcal{B}\hat{f})(w) = (\mathcal{B}f)(iw).
\end{equation}

\begin{thm}\label{T:gaussian-bound-for-bargmann}
Let $a\in (0,1)$.  If $f \in E(a)$
then there is a constant $C$ depending only on $a$ and $n$ such that
$\abs{\mathcal{B}f(w)}\le C e^{H(w)/4}$ for all $w\in\C^n$, where 
\begin{equation*}
H(u+iv)=
\begin{cases}
\mu u^2+v^2, & \text{if $\norm{v} \le \sqrt{\mu}\norm{u}$},\\
2\sqrt{\mu} \norm{u}\norm{v}, &
\text{if $\norm{v}/\norm{u} \in (\mu^{1/2},\mu^{-1/2})$},\\
u^2+\mu v^2, &
\text{if $\norm{u} \le \sqrt{\mu}\norm{v}$},
\end{cases}
\end{equation*}
for $u, v \in \R^n$.
\end{thm}

If $\abs{f}\le g_a$, then
\begin{equation*}
\begin{aligned}
\abs{\int_{\R^n} e^{w\cdot x} e^{-\norm{x}^2/2} f(x) \, dx}
\le & \; \int_{\R^n} e^{u\cdot x - (1+a)\norm{x}^2/2} \, dx \\
  = & \; e^\frac{u^2}{2(1+a)} 
           \int_{\R^n} e^{-\frac{1+a}{2} \norm{x - \frac{u}{1+a}}^2} \, dx \\
  = & \; \(\frac{2\pi}{1+a}\)^{n/2} e^{\frac{u^2}{2(1+a)}},
\end{aligned}
\end{equation*}
and so
\begin{equation}\label{E:naive-estimate-1}
\begin{aligned}
\abs{\mathcal{B}f(w)}
\le & \; \(\frac{2}{1+a}\)^{n/2}
           \exp\(\frac{v^2 - u^2}{4} + \frac{u^2}{2(1+a)}\) \\
  = & \; \(\frac{2}{1+a}\)^{n/2}
           \exp\(\frac{v^2 + \mu u^2}{4}\) \\
\end{aligned}
\end{equation}
where $\mu=\frac{1-a}{1+a}$.

If $\abs{\hat{f}}\le g_a$, it follows from equations
(\ref{E:bargmann-fourier}) and (\ref{E:naive-estimate-1})
that
\begin{equation*}
\abs{\mathcal{B}f(w)}\le \(\frac{2}{1+a}\)^{n/2} \exp\(\frac{u^2+\mu v^2}{4}\).
\end{equation*}

This, together with equation (\ref{E:naive-estimate-1}) leads to the
estimate
\begin{equation*}
\log \abs{\mathcal{B}f(w)}\le C\min\{\mu u^2 + v^2, u^2+\mu v^2\}.
\end{equation*}
whenever $f\in E(a)$, and $C$ depends only on $a$ and $n$.

Since $\mathcal{B}f(w)$ is entire, the function $\log \abs{\mathcal{B}f(w)}$ is a
plurisubharmonic function on $\C^n$.  Therefore, Theorem
\ref{T:gaussian-bound-for-bargmann} would follow immediately
from the following theorem.

\begin{thm}\label{T:psh-minorant}
Let $\mu\in (0,1)$.  Suppose $\psi$ is a plurisubharmonic function on $\C^n$ such
that
\begin{equation*}
\psi(u+iv) \le \min\{\mu u^2 + v^2, u^2+\mu v^2\},
\quad\text{for all $u,v\in\R^n$}.
\end{equation*}
If $\norm{v}/\norm{u} \in (\mu^{1/2}, \mu^{-1/2})$ then
\begin{equation*}
\psi(u+iv) \le 2\sqrt{\mu}\norm{u}\norm{v}.
\end{equation*}
\end{thm}
 
The proof of Theorem \ref{T:psh-minorant} requires some preparation.

We start with a version of the Phragm\'en-Lindel\"of principle which will be
most useful to us later.

\begin{thm}[Phragm\'en-Lindel\"of]\label{T:Phragmen-Lindelof}
Let $\theta_0\in (0,\pi/4)$ and let
\begin{equation*}
\Omega=\left\{\zeta\in\C\setminus\{0\} \st
         \theta_0 < \arg(\zeta) < \frac{\pi}{2}-\theta_0 \right\}.
\end{equation*}
Suppose $\psi:\Omega\to\R$ is upper semi-continuous, subharmonic on $\Omega$ and there exists $K\in\R$ such that
\begin{equation*}
\psi(\zeta) \le K (\abs{\zeta}^2+\abs{\zeta}^{-2}).
\end{equation*}
Assume that
\begin{equation*}
\limsup_{\zeta\to\zeta_0} \psi(\zeta) \le M
\end{equation*}
when $\arg(\zeta_0)=\theta_0$ or 
$\arg(\zeta_0)=\pi/2-\theta_0$.
Then $\psi\le M$.
\end{thm}



For $(a,b)\in\R^2\setminus\{(0,0)\}$, define 
$\ell_{(a,b)}:\(\C\setminus\{0\}\) \to \C^2$ by
\begin{equation*}
\ell_{(a,b)}(\zeta) =
\begin{bmatrix}
a & b\\
-b& a
\end{bmatrix}
\begin{bmatrix}
\zeta\\
\zeta^{-1}
\end{bmatrix}
=
\begin{bmatrix}
a\zeta + b\zeta^{-1}\\
-b\zeta + a\zeta^{-1}
\end{bmatrix}
.
\end{equation*}

\begin{lem}\label{L:two-dim}
If $\{w_1, w_2\}$ is an $\R$-linearly independent subset of $\C$, then
there exist $(a,b)\in\R^2\setminus\{(0,0)\}$ and $\zeta\in\C\setminus\{0\}$
such that $\ell_{(a,b)}(\zeta)=(w_1, w_2)$.
\end{lem}

\begin{proof}
Let $\{w_1, w_2\}$ be an $\R$-linearly independent subset of $\C$.  Then
$w_1, w_2\ne 0$ and $\frac{w_1}{w_2} \notin \R$.
Therefore
\begin{equation*}
\frac{w_1^2-w_2^2}{w_1 w_2} = \frac{w_1}{w_2} - \(\frac{w_1}{w_2}\)^{-1} \notin \R,
\end{equation*}
and so
\begin{equation*}
c (w_1^2-w_2^2) +  d w_1 w_2 \neq 0
\end{equation*}
for all $(c,d)\in\R^2\setminus\{(0,0)\}$.
Choose $(c,d)\in\R^2\setminus\{(0,0)\}$ such that
\begin{equation*}
\Im\(c (w_1^2-w_2^2) +  d w_1 w_2\)=0,
\end{equation*}
e.g.\ $c=-\Im (w_1 w_2)$ and $d=\Im (w_1^2-w_2^2)$.
Then $c (w_1^2-w_2^2) +  d w_1 w_2$ is a nonzero real number, and by replacing
$c$ and $d$ with their negatives, we may assume
\begin{equation*}
\beta:= c (w_1^2-w_2^2) +  d w_1 w_2 > 0.
\end{equation*}

There exist $a',b' \in\R$ such that $c=a'b'$ and $d=a'^2-b'^2$.  Indeed, if
$\gamma \in \C$ and $\gamma^2=d+2ic$, we may take $a'=\Re(\gamma)$ and
$b'=\Im(\gamma)$. Observe that $(a',b') \ne (0,0)$.

Let $\lambda=\sqrt{\beta}/(a'^2+b'^2)$, and put $a=\lambda a'$ and
$b=\lambda b'$.  Then $(a,b)\in\R^2\setminus\{(0,0)\}$ and
\begin{equation*}
\begin{aligned}
(a^2+b^2)^2
=&\; \lambda^4 (a'^2+b'^2)^2\\
=&\; \lambda^2 \beta\\
=&\; ab (w_1^2-w_2^2) + (a^2-b^2) w_1 w_2.
\end{aligned}
\end{equation*}

Put $\zeta=\frac{aw_1-bw_2}{a^2+b^2}$.  Then
\begin{equation*}
\begin{aligned}
\zeta \frac{bw_1+aw_2}{a^2+b^2}
=&\; \frac{(aw_1-bw_2)(bw_1+aw_2)}{(a^2+b^2)^2}\\
=&\; \frac{ab (w_1^2-w_2^2) + (a^2-b^2) w_1 w_2}{(a^2+b^2)^2}\\
=1.
\end{aligned}
\end{equation*}
Therefore $\zeta^{-1}=\frac{bw_1+aw_2}{a^2+b^2}$.  Therefore
\begin{equation*}
\begin{aligned}
\ell_{(a,b)}(\zeta)
=&\;
\begin{bmatrix}
a & b\\
-b& a
\end{bmatrix}
\begin{bmatrix}
\zeta\\
\zeta^{-1}
\end{bmatrix}\\
=&\;
\begin{bmatrix}
a & b\\
-b& a
\end{bmatrix}
\begin{bmatrix}
\frac{aw_1-bw_2}{a^2+b^2}\\
\frac{bw_1+aw_2}{a^2+b^2}
\end{bmatrix}\\
=&\;
\frac{1}{a^2+b^2}
\begin{bmatrix}
a & b\\
-b& a
\end{bmatrix}
\begin{bmatrix}
a & -b\\
b & a
\end{bmatrix}
\begin{bmatrix}
w_1\\
w_2
\end{bmatrix}\\
=&\;
\begin{bmatrix}
w_1\\
w_2
\end{bmatrix}.
\end{aligned}
\end{equation*}
\end{proof}

Let $n$ be an integer greater than $1$.  Regard $\operatorname{O}(n,\R)$
as a subgroup of $\operatorname{U}(n)$.  Explicitly, if
$A=[a_{jk}] \in \operatorname{O}(n,\R)$ and $w=(w_1, \dots, w_n) \in \C^n$,
then
\begin{equation*}
(Aw)_j = \sum_{k=1}^n a_{jk} w_k.
\end{equation*}
Note that if $A \in \operatorname{O}(n,\R)$ and $w=u+iv$ where $u, v \in \R^n$,
then $Aw = Au + i Av$.

\begin{lem}\label{L:reduction-to-two}
Suppose $w\in\C^n$ and $\{\Re(w), \Im(w)\}$ is a linearly independent set
in $\R^n$.  Then there exists $B\in \operatorname{O}(n,\R)$ such that
$(Bw)_j=0$ for $j>2$.  Moreover, the set $\{(Bw)_1, (Bw)_2\}$ is $\R$-linearly
independent.
\end{lem}

\begin{proof}
Write $u= \Re(w)$ and $v= \Im(w)$.  By Witt's theorem there exists
$B\in \operatorname{O}(n,\R)$ such that
$Bu = \(\norm{u}, 0, \dots, 0\)$ and
$Bv = \(v\cdot u/\norm{u}, \(v^2
        - (v\cdot u/\norm{u})^2\)^{1/2}, 0, \cdots, 0\)$.
Therefore $(Bw)_j = (Bu+iBv)_j=0$ for $j>2$.
Since $\{u,v\}$ is linearly independent, $\abs{v\cdot u} < \norm{u}\norm{v}$,
and hence $\{(Bw)_1, (Bw)_2\}$ is $\R$-linearly independent.
\end{proof}

For $r\in\R$ and $A\in\operatorname{O}(n,\R)$, define
$L_{(r,A)}:\C\setminus\{0\} \to \C^n$
by
\begin{equation*}
L_{(r, A)}(\zeta)=rA(\zeta, \zeta^{-1}, 0, \dots, 0).
\end{equation*}

Write $\zeta=\xi+i\eta$ where $\xi,\eta\in\R$.  Since
$A\in\operatorname{O}(n,\R)$,
\begin{equation}\label{E:shape-of-leaf}
\begin{aligned}
\norm{\Re(L_{(r, A)}(\zeta))}
=&\; r\norm{\Re(\zeta,\zeta^{-1},0,\dots,0)}\\
=&\; r\norm{(\xi,\xi/(\xi^2+\eta^2),0,\dots,0)}\\
=&\; r \abs{\xi}\(1+\frac{1}{\xi^2+\eta^2}\)^{1/2}, \quad\text{and}\\
\norm{\Im(L_{(r, A)}(\zeta))}
=&\; r\norm{\Im(\zeta,\zeta^{-1},0,\dots,0)}\\
=&\; r\norm{(\eta,-\eta/(\xi^2+\eta^2),0,\dots,0)}\\
=&\; r \abs{\eta}\(1+\frac{1}{\xi^2+\eta^2}\)^{1/2}.
\end{aligned}
\end{equation}

\begin{lem}\label{L:foliation}
Suppose $w\in\C^n$ and $\{\Re(w), \Im(w)\}$ is a linearly independent set
in $\R^n$.  Then there exist
$r\in(0,\infty)$, $A\in\operatorname{O}(n,\R)$ and
$\zeta\in\C\setminus(\R\cup i\R)$ such that $L_{(r,A)}(\zeta)=w$.
Moreover,
$\frac{\abs{\Im(\zeta)}}{\abs{\Re(\zeta)}}=\frac{\norm{\Im(w)}}{\norm{\Re(w)}}$.
\end{lem}

\begin{proof}
By Lemma \ref{L:reduction-to-two}, there exists $B\in \operatorname{O}(n,\R)$
such that $(Bw)_j=0$ for $j>2$
and $\{(Bw)_1, (Bw)_2\}$ is $\R$-linearly independent.  Therefore by
Lemma \ref{L:two-dim}, there exist $(a,b) \in \R^2\setminus\{(0,0)\}$ such that
$(Bw)_1=a\zeta+b\zeta^{-1}$ and $(Bw)_2=-b\zeta+a\zeta^{-1}$.  Let $r=\sqrt{a^2+b^2}$ and define
\begin{equation*}
c_{jk}=
\begin{cases}
a/r, & j=k \in \{1, 2\}, \\
b/r, & j=1, k=2, \\
-b/r, & j=2, k=1,\\
1, & j=k \notin \{1, 2\}, \\
0, & \text{otherwise},
\end{cases}
\end{equation*}
and let $C=[c_{jk}]_{j,k=1}^n$.  Then $C \in \operatorname{O}(n,\R)$.  Put
$A=B^{-1}C$.  Then $A \in \operatorname{O}(n,\R)$ and
\begin{equation*}
\begin{aligned}
L_{(r,A)}(\zeta)
=&\; rA(\zeta,\zeta^{-1},0, \dots, 0)\\
=&\; B^{-1} rC(\zeta, \zeta^{-1}, 0, \dots, 0)\\
=&\; B^{-1} (a\zeta + b\zeta^{-1}, -b\zeta + a\zeta^{-1}, 0, \dots, 0)\\
=&\; B^{-1} ((Bw)_1, (Bw)_2, 0, \dots, 0)\\
=&\; w.
\end{aligned}
\end{equation*}
Since $\Re(w)\ne 0$, it follows from equation (\ref{E:shape-of-leaf})
that $\Re(\zeta)\ne 0$, $\Im(\zeta)\ne 0$ and
$\frac{\abs{\Im(\zeta)}}{\abs{\Re(\zeta)}}=\frac{\norm{\Im(w)}}{\norm{\Re(w)}}$.
\end{proof}


We are now ready to prove Theorem \ref{T:psh-minorant}.

Let $\Psi:\C^n\to\R$ be defined by $\Psi(w)=\norm{\Re(w)}\norm{\Im(w)}$
and put $T=\psi-2\sqrt{\mu}\Psi$.  
Let $u,v\in\R^n$ and assume $\norm{v}/\norm{u} \in (\mu^{1/2}, \mu^{-1/2})$.
Let $\theta_0 = \arctan(\sqrt{\mu})$.  Then $\theta_0\in (0,\pi/4)$.
Write $w=u+iv$.

If $\{u,v\}$ is linearly independent, then by Lemma \ref{L:foliation},
there exist $r\in (0,\infty)$, $A\in\operatorname{O}(n,\R)$ and
$\zeta_0\in\C\setminus\{0\}$ such that $w=L_{(r,A)}(\zeta_0)$.
Since
$\frac{\abs{\Im(\zeta_0)}}{\abs{\Re(\zeta_0)}}=\norm{v}/\norm{u}\in
(\mu^{1/2}, \mu^{-1/2})$,
it follows that
$\arg(\zeta_0)\in ((k-1)\pi/2+\theta_0,\, k\pi/2-\theta_0)$
if $\zeta_0$ is in the $k$-th quadrant.
Without loss of generality, we may assume $k=1$.

Observe that for fixed
$r$ and $A$, the function $L_{(r,A)}$ is holomorphic, $\Psi\circ L_{(r,A)}$ is
harmonic in the first quadrant
and
\begin{equation*}
\abs{\Psi\circ L_{(r,A)}(\zeta)} \le r^2 (\abs{\zeta}^2+\abs{\zeta}^{-2})
\end{equation*}
there.  The second and third observations follow from
equation (\ref{E:shape-of-leaf}).
It follows that $T\circ L_{(r,A)}$ is subharmonic in the
first quadrant and 
\begin{equation*}
T\circ L_{(r,A)}(\zeta) \le 3r^2 (\abs{\zeta}^2+\abs{\zeta}^{-2}).
\end{equation*}

Write $\zeta=\xi+i\eta$, where $\xi,\eta\in\R$.
Suppose $\arg(\zeta)=\theta_0$. Then $\eta=\sqrt{\mu}\,\xi$, so
$\norm{\Im(L_{(r,A)}(\zeta))}=\sqrt{\mu}\norm{\Re(L_{(r,A)}(\zeta))}$.
Since $2\mu \le 1+\mu^2$, it follows that
$$
\begin{aligned}
\psi\circ L_{(r,A)}(\zeta)
\le&\; 2\mu\norm{\Re(L_{(r,A)}(\zeta))}^2\\
  =&\; 2\mu r^2 \xi^2\(1+\frac{1}{\xi^2+\eta^2}\).
\end{aligned}
$$
Together with equation (\ref{E:shape-of-leaf}), this implies
$$
\begin{aligned}
T\circ L_{(r,A)}(\zeta)
  =&\; \psi\circ L_{(r,A)}(\zeta) - 2\sqrt{\mu}\Psi\circ L_{(r,A)}(\zeta)\\
\le&\; 0.
\end{aligned}
$$

Similarly, if
$\arg(\zeta)=\pi/2-\theta_0$ then $\xi=\sqrt{\mu}\,\eta$, and so
$T\circ L_{(r,A)}(\zeta) \le 0$.  It follows from the Phragm\'en-Lindel\"of
principle (Theorem \ref{T:Phragmen-Lindelof}) that
$T\circ L_{(r,A)}(\zeta) \le 0$ whenever $\arg(\zeta)\in [\theta_0, \pi/2-\theta_0]$.
In particular, $T(w)\le 0$.

If $\{u,v\}$ is linearly dependent, then there exists $\zeta_0\in\C$
such that $w=\zeta_0u$.  Since
$\frac{\abs{\Im(\zeta_0)}}{\abs{\Re(\zeta_0)}}=\norm{v}/\norm{u}\in
(\mu^{1/2}, \mu^{-1/2})$,
it follows that
$\arg(\zeta_0)\in ((k-1)\pi/2+\theta_0,\, k\pi/2-\theta_0)$
if $\zeta_0$ is in the $k$-th quadrant.
Without loss of generality, we may assume $k=1$.

Observe that for fixed $u$, the function $T(u\zeta)$ is subharmonic in the
first quadrant and
\begin{equation*}
T(u\zeta) \le 3u^2\abs{\zeta}^2.
\end{equation*}

Write $\zeta=\xi+i\eta$ where $\xi,\eta\in\R$.
If $\arg(\zeta)=\theta_0$, then $\eta=\sqrt{\mu}\,\xi$, so
$$
\begin{aligned}
\psi(u\zeta)
\le&\; 2\mu u^2\xi^2, \quad\text{and}\\
\Psi(u\zeta)
  =&\; \sqrt{\mu}u^2\xi^2,
\end{aligned}
$$
and so $T(u\zeta) \le 0$.  Similarly, if
$\arg(\zeta)=\pi/2-\theta_0$ then $\xi=\sqrt{\mu}\,\eta$, and so
$T(u\zeta) \le 0$.  It follows from the Phragm\'en-Lindel\"of
principle (Theorem \ref{T:Phragmen-Lindelof}) that
$T\circ L_{(r,A)}(\zeta) \le 0$ whenever $\arg(\zeta)\in (\theta_0, \pi/2-\theta_0)$.
In particular $T(w)\le 0$.

\section{Exponential decay of Hermite projections}\label{S:hermite}

Given $F\in \F_n$, there exist unique $c_\alpha\in\C$,
$\alpha\in(\N\cup\{0\})^n$ such that
\begin{equation*}
F(w)=\sum_{k=0}^{\infty} \sum_{\abs{\alpha}=k} c_{\alpha} w^\alpha,
\end{equation*}
where the series on the right converges uniformly on compact
subsets of $\C$.
Define
\begin{equation*}
\mathcal{P}_k(F)(w)=\sum_{\abs{\alpha}=k} c_{\alpha} w^\alpha
\end{equation*}
Then $\mathcal{P}_k: \F_n \to \F_n$.
Observe that the Bargmann transform intertwines the Hermite projection
$P_k$ with $\mathcal{P}_k$, i.e., $\mathcal{P}_k\mathcal{B}=\mathcal{B}P_k$.

Let $F:\C^n \to \C$ be an entire function. Let $w,\xi \in \C^n$. Then the
\emph{directional derivative} of $F$ at $w$ in the direction $\xi$ is given by
\begin{equation*}
(D_{\xi}F)(w) =\lim_{h\to 0}\frac{F(w+h\xi)-F(w)}{h}.
\end{equation*}
It is easy to check that
\begin{equation*}
D_{\xi}F(w) = \(\xi_1\frac{\partial}{\partial w_1}+\cdots
                      +\xi_n\frac{\partial}{\partial w_n}\) F(w).
\end{equation*}

\begin{lem}
Let $F\in\F_n$.  Then
\begin{equation*}
\mathcal{P}_k(F)(\xi) = \frac{(D_{\xi}^kF)(0)}{k!},
\end{equation*}
and so $\mathcal{P}_k(F)(\xi)$ depends only on the values of $F$
on $\C\xi$.
\end{lem}

\begin{proof}
Observe that
\begin{equation*}
\begin{aligned}
(D_{\xi})^k\(\sum_{\abs{\alpha}= k}c_{\alpha}w^\alpha\)(0)
=&\;
\(\xi_1\frac{\partial}{\partial w_1}+\cdots+
                                 \xi_n\frac{\partial}{\partial w_n}\)^k
\(\sum_{\abs{\alpha}= k}c_{\alpha}w^\alpha\)(0)\\
=&\;
\sum_{\abs{\beta}=k} {k\choose\beta} \xi^\beta \(\frac{\partial}{\partial w}\)^\beta
\(\sum_{\abs{\alpha}= k}c_{\alpha}w^\alpha\)(0)\\
=&\;
\sum_{\abs{\beta}=k} {k\choose\beta} \xi^\beta c_\beta \beta!\\
=&\;
k! \sum_{\abs{\beta}=k} \xi^\beta c_\beta\\
=&\;
k! \mathcal{P}_k(F)(\xi),
\end{aligned}
\end{equation*}
and if $t\neq k$, then
\begin{equation*}
(D_{\xi})^k\(\sum_{\abs{\alpha}= t}c_{\alpha}w^\alpha\)(0)=0.
\end{equation*}
Therefore $\(D_{\xi}\)^k(F)(0)=k! \mathcal{P}_k(F)(\xi)$.
\end{proof}

\begin{lem}\label{L:Fock-norm}
If $p$ is a homogeneous polynomial of degree $k$ on $\C^n$, then
\begin{equation*}
\norm{p}_{\F_n}^2= \frac{2^{(k-1)}\Gamma(k+n)}{\pi^{n/2}}
\int_{S^{2n-1}} \abs{p(\sigma)}^2\,d\sigma,
\end{equation*}
where $S^{2n-1}$ is the unit sphere in $\C^n$.
\end{lem}

\begin{proof}
Let $S^{2n-1}$ denote the unit sphere in $\C^n$.  Then
\begin{equation*}
\begin{aligned}
\norm{p}_{\F_n}^2
=&\;
\frac{1}{(4\pi)^{n/2}} \int_{\C^n}\abs{p(w)}^2e^{-\frac12\norm{w}^2}\,dw\\
=&\;
\frac{1}{(4\pi)^{n/2}} \int_0^\infty \int_{S^{2n-1}} \abs{p(r\sigma)}^2
e^{-\frac{r^2}{2}} r^{(2n-1)}\,d\sigma \,dr\\
=&\;
\frac{1}{(4\pi)^{n/2}} \int_0^\infty \int_{S^{2n-1}} \abs{p(\sigma)}^2
e^{-\frac{r^2}{2}} r^{(2n+2k-1)}\,d\sigma \,dr\\
=&\;
\frac{1}{(4\pi)^{n/2}} \(\int_0^\infty e^{-\frac{r^2}{2}} r^{(2n+2k-1)}\,dr\)
\(\int_{S^{2n-1}} \abs{p(\sigma)}^2\,d\sigma\)\\
=&\;
\frac{2^{(k-1)}\Gamma(k+n)}{\pi^{n/2}}
\int_{S^{2n-1}} \abs{p(\sigma)}^2\,d\sigma.
\end{aligned}
\end{equation*}
\end{proof}

Recall that $\operatorname{U}(1)$ acts on $S^{2n-1}$ by
$e^{i\theta}(w_1, \dots, w_n)=(e^{i\theta}w_1, \dots, e^{i\theta}w_n)$ and
the quotient space is $\C P^{n-1}$, the complex $(n-1)$-dimensional
projective space.  The image of $w=(w_1, \dots, w_n)$ under the
quotient map will be denoted $[w]$ or $[w_1, \dots, w_n]$.  If
$w, w'\in S^{2n-1}$, we put
\begin{equation*}
d([w],[w'])=\cos^{-1}\(\abs{\<w,w'\>}\).
\end{equation*}
Then $d$ is well defined, and defines a metric on $\C P^{n-1}$, which
comes from a Riemannian metric called the Fubini-Study metric.  It
is well known that the quotient map from $S^{2n-1}$ to $\C P^{n-1}$
is a Riemannian submersion and that
\begin{equation*}
\C P^1=\{[w_1, w_2, \dots, w_n] \in \C P^{n-1} \st w_j=0,\, j>2\}
\end{equation*}
is totally geodesic (see \cite[Corollary 3.2]{chen-tadashi}).

Let $Q= \{[w_1, \dots, w_n]\in \C P^{n-1} \st w_1^2+\cdots + w_n^2=0\}$.
Since the gradient of $w_1^2+\cdots+w_n^2$ does not vanish unless
$w_1=\cdots=w_n=0$, it follows that $Q$ is a smooth submanifold of $\C P^{n-1}$.

\begin{lem}
Let $w=u+iv\in S^{2n-1}$ be such that \{u,v\} is linearly independent.  Then
\begin{equation*}
d([w],Q)=\cos^{-1}
\(\frac{1}{\sqrt{2}}\sqrt{1+2\sqrt{\norm{v}^2\norm{u}^2-(u\cdot v)^2}}\)
\end{equation*}
\end{lem}

\begin{proof}
By the proof of Lemma \ref{L:reduction-to-two} there exists
$A\in \operatorname{O}(n,\R)$ such that
\begin{equation*}
Aw=\(\norm{u}+i\frac{v\cdot u}{\norm{u}},
       i\(\norm{v}^2-\(\frac{v\cdot u}{\norm{u}}\)^2\)^{1/2}, 0, \dots, 0\),
\end{equation*}
and $\{(Aw)_1, (Aw)_2\}$ is linearly independent.
Observe that $d$ and $Q$ are $\operatorname{O}(n,\R)$-invariant.
Therefore
\begin{equation*}
\begin{aligned}
d([w],Q)
=&\; d([Aw], Q)\\
=&\; d([Aw], Q\cap \C P^1) \qquad\text{(by Lemma \ref{L:ld})}\\
=&\; d\([Aw], \(\frac{1}{\sqrt{2}},\frac{i}{\sqrt{2}},0,\dots, 0\)\)\\
=&\; \cos^{-1}\(\frac{1}{\sqrt{2}}\abs{\< [Aw],\(1,i,0,\dots, 0\)\>}\)\\
=&\; \cos^{-1}\(\frac{1}{\sqrt{2}}\abs{
\norm{u}+i\frac{v\cdot u}{\norm{u}} +
\(\norm{v}^2-\frac{(v\cdot u)^2}{\norm{u}^2}\)^{1/2}}\)\\
=&\; \cos^{-1}
\(\frac{1}{\sqrt{2}}\sqrt{1+2\sqrt{\norm{v}^2\norm{u}^2-(u\cdot v)^2}}\).
\end{aligned}
\end{equation*}

\end{proof}

Define $h_1,h_2 :\C^n \to \R$ by
\begin{equation*}
h_1(w)= \norm{u}^2,
\quad \text{and} \quad
h_2(w)= \norm{v}^2.
\end{equation*}
Let $w=u+iv\in S^{2n-1}$.
For $\theta \in [0,2\pi]$,
\begin{equation*}
e^{i\theta}w= u\cos{\theta}-v\sin{\theta} +i(u\sin{\theta}+v\cos{\theta}).
\end{equation*}
Therefore
\begin{equation*}
\begin{aligned}
h_1(e^{i\theta}w)
=&\;
(u_1\cos{\theta}-v_1\sin{\theta})^2+ \cdots +
(u_n\cos{\theta}-v_n\sin{\theta})^2\\
=&\;
\norm{u}^2\cos^2{\theta}+\norm{v}^2\sin^2{\theta}
-2u\cdot v\cos{\theta} \sin{\theta}\\
=&\;
\frac{\norm{u}^2+\norm{v}^2}{2}+\frac{\norm{u}^2-\norm{v}^2}{2}\cos{(2\theta)}
-u\cdot v\sin{(2\theta)}\\
=&\;
\frac12 + \frac12 \sqrt{\(\norm{u}^2-\norm{v}^2\)^2 +4(u\cdot v)^2}
\cos{(2\theta+2\tau_w)}\\
=&\;
\frac12 + \frac12 \sin{(2 d([w],Q))}\cos{(2\theta+2\tau_w)},
\end{aligned}
\end{equation*}
where $\tan{(2\tau_w)}=\frac{2u\cdot v}{\norm{u}^2-\norm{v}^2}$.
A similar calculation gives
\begin{equation*}
h_2(e^{i\theta}w)=\frac12-\frac12 \sin{(2 d([w],Q))}\cos{(2\theta+2\tau_w)}.
\end{equation*}

Observe that $\frac{h_2(e^{i\theta}w)}{h_1(e^{i\theta}w)}\in (\mu,\mu^{-1})$
if and only if
\begin{equation*}
\sin{(2 d([w],Q))}\cos{(2\theta+2\tau_w)}\in (-a,a).
\end{equation*}
Then
\begin{equation*}
\begin{aligned}
H(e^{i\theta}w)
=&\;
\begin{cases}
\mu h_1(e^{i\theta}w)+ h_2(e^{i\theta}w), & 
\text{if $h_2(e^{i\theta}w) \le \mu h_1(e^{i\theta}w)$},\\
2\sqrt{\mu h_1(e^{i\theta}w)h_2(e^{i\theta}w)}, &
\text{if $\sin{(2 d([w],Q))}\cos{(2\theta+2\tau_w)}\in (-a,a)$},\\
h_1(e^{i\theta}w)+ \mu h_2(e^{i\theta}w), & 
\text{if $h_1(e^{i\theta}w) \le \mu h_2(e^{i\theta}w)$}\\
\end{cases}\\
=&\;
\begin{cases}
\frac{1+\mu}{2}+ \frac{\mu-1}{2}\sin{(2 d([w],Q))}\cos{(2\theta+2\tau_w)}, & 
\text{if $a\leq \sin{(2 d([w],Q))}\cos{(2\theta+2\tau_w)}$},\\
\sqrt{\mu \(1-\sin^2{(2 d([w],Q))}\cos^2{(2\theta+2\tau_w)}\)}, &
\text{if $\sin{(2 d([w],Q))}\cos{(2\theta+2\tau_w)}\in (-a,a)$},\\
\frac{1+\mu}{2}+ \frac{1-\mu}{2}\sin{(2 d([w],Q))}\cos{(2\theta+2\tau_w)}, & 
\text{if $\sin{(2 d([w],Q))}\cos{(2\theta+2\tau_w)} \leq -a$}\\
\end{cases}\\
=&\;
\begin{cases}
\sqrt{\mu \(1-\sin^2{(2 d([w],Q))}\cos^2{(2\theta+2\tau_w)}\)}, &
\text{if $\sin{(2 d([w],Q))}\abs{\cos{(2\theta+2\tau_w)}}\leq a$},\\
\frac{1+\mu}{2}\(1-a\sin{(2 d([w],Q))}\abs{\cos{(2\theta+2\tau_w)}}\), & 
\text{otherwise}.
\end{cases}
\end{aligned}
\end{equation*}

\begin{lem}
For $L\in \C P^{n-1}$, there exists $w\in L$ such that $\tau_w=0$.
\end{lem}

\begin{proof}
Let $w'\in L$. Write $w'=u'+iv'$, where $u',v' \in \R^n$.
There exists $\theta \in [0,\pi]$ such that
\begin{equation*}
\(\cos{2\theta}, \sin{2\theta}\) \cdot 
                \(u'\cdot v',\norm{u'}^2-\norm{v'}^2\)=0.
\end{equation*}
Put $u+iv=w=e^{i\theta}w'$. Then $w\in L$ and
\begin{equation*}
\begin{aligned}
\tan(2\tau_w)
=&\; \frac{2u\cdot v}{\norm{u}^2-\norm{v}^2}\\
=&\; \frac{2\(u'\cos{\theta}-v'\sin{\theta}\)\cdot \(u'\sin{\theta}
                         +v'\cos{\theta}\)}{\norm{u}^2-\norm{v}^2}\\
=&\; (\norm{u'}^2-\norm{v'}^2)\sin{2\theta} + (u' \cdot v')\cos{2\theta}\\
=&\; 0.
\qedhere
\end{aligned}
\end{equation*}

\end{proof}

If $w\in L$ is such that $\tau_w=0$, then
\begin{equation*}
H(e^{i\theta}w)=
\begin{cases}
\sqrt{\mu \(1-\sin^2{(2 d([w],Q))}\cos^2{(2\theta)}\)}, &
\text{if $\sin{(2 d([w],Q))}\abs{\cos{(2\theta)}}\leq a$},\\
\frac{1+\mu}{2}\(1-a\sin{(2 d([w],Q))}\abs{\cos{(2\theta)}}\), & 
\text{otherwise}.
\end{cases}
\end{equation*}

For $0\leq \theta \leq \pi/2$, define
\begin{equation*}
P_w(\theta)=
\begin{cases}
\sqrt{\mu}-\frac{16\sqrt{\mu}\(1-\cos{(2d([w],Q))}\)}{\pi^2}
\(\theta-\frac{\pi}{4}\)^2, & 
\text{if $\sin{(2 d([w],Q))}\leq a$},\\
\sqrt{\mu}-\frac{16\sqrt{\mu}(1-\sqrt{\mu})^2}{\pi^2(1+\mu)}
\(\theta-\frac{\pi}{4}\)^2, &
\text{otherwise}.
\end{cases}
\end{equation*}

We now prove that $H(e^{i\theta}w) \leq P_w(\theta)$,
$0\leq \theta \leq \pi/2$, using the following lemma.
For proof, see Appendix A.

\begin{lem}\label{T:parabola-bound}
For $c\in (0,1]$, let $\alpha=4(1-\sqrt{1-c})/\pi^2$.  Then
\begin{equation*}
\sqrt{1-c\sin^2 x} \le 1-\alpha x^2, \qquad x\in [-\pi/2,\pi/2].
\end{equation*}
\end{lem}

\begin{cor}\label{L:parabola-bound}
If $0\leq \theta \leq \pi/2$, then $H(e^{i\theta}w) \leq P_w(\theta)$.
\end{cor}

\begin{proof}
Case 1: If $\sin{(2 d([w],Q))}\leq a$:

Then
\begin{equation*}
\begin{aligned}
H(e^{i\theta}w)
=&\;
\sqrt{\mu \(1-\sin^2{(2 d([w],Q))}\cos^2{(2\theta)}\)}\\
=&\;
\sqrt{\mu}\sqrt{\(1-\sin^2{(2 d([w],Q))}\sin^2{\(2\theta-\frac{\pi}{2}\)}\)}.
\end{aligned}
\end{equation*}
By Theorem \ref{T:parabola-bound},
\begin{equation*}
H(e^{i\theta}w) \leq \sqrt{\mu}\(1-\alpha \(2\theta-\frac{\pi}{2}\)^2\),
\end{equation*}
where $\alpha=\frac{4}{\pi^2}(1-\cos(2 d([w],Q)))$. Therefore
\begin{equation*}
H(e^{i\theta}w) \leq \sqrt{\mu}-\frac{16\sqrt{\mu}}{\pi^2}(1-\cos(2 d([w],Q)))
\(\theta-\frac{\pi}{4}\)^2
=P_w(\theta).
\end{equation*}

Case 2: If $\sin{(2 d([w],Q))}>a$:

Then
\begin{equation*}
\begin{aligned}
H(e^{i\theta}w)
=&\;
\begin{cases}
\sqrt{\mu \(1-\sin^2{(2 d([w],Q))}\cos^2{(2\theta)}\)}, &
\text{if $\sin{(2 d([w],Q))}\abs{\cos{(2\theta)}}\leq a$},\\
\frac{1+\mu}{2}\(1-a\sin{(2 d([w],Q))}\abs{\cos{(2\theta)}}\), & 
\text{otherwise}
\end{cases}\\
<&\;
\begin{cases}
\sqrt{\mu}\sqrt{1-a^2\cos^2{(2\theta)}}, &
\text{if $\sin{(2 d([w],Q))}\abs{\cos{(2\theta)}}\leq a$},\\
\frac{1+\mu}{2}\(1-a^2\), & 
\text{otherwise}.
\end{cases}
\end{aligned}
\end{equation*}

If $\sin{(2 d([w],Q))}\abs{\cos{(2\theta)}}\leq a$, then by Theorem
\ref{T:parabola-bound}, it follows that
\begin{equation*}
\begin{aligned}
H(e^{i\theta}w)
<&\;
\sqrt{\mu}\sqrt{1-a^2\sin^2{\(2\theta-\frac{\pi}{2}\)}}\\
\leq &\;
\sqrt{\mu}\(1-4\alpha \(\theta-\frac{\pi}{4}\)^2\),
\end{aligned}
\end{equation*}
where $\alpha=\frac{4}{\pi^2}(1-\sqrt{1-a^2})=\frac{4}{\pi^2}
\frac{(1-\sqrt{\mu})^2}{(1+\mu)}$, and hence
\begin{equation*}
H(e^{i\theta}w)<\sqrt{\mu}-\frac{16\sqrt{\mu}(1-\sqrt{\mu})^2}{\pi^2(1+\mu)}
\(\theta-\frac{\pi}{4}\)^2
= P_w(\theta).
\end{equation*}

If $\sin{(2 d([w],Q))}\abs{\cos{(2\theta)}}>a$, then
\begin{equation*}
H(e^{i\theta}w)< \frac{(1+\mu)}{2}(1-a^2)=\frac{2\mu}{1+\mu}.
\end{equation*}
Observe that
\begin{equation*}
\begin{aligned}
P_w(\theta)
=&\;
\sqrt{\mu}-\frac{16\sqrt{\mu}(1-\sqrt{\mu})^2}{\pi^2(1+\mu)}
\(\theta-\frac{\pi}{4}\)^2\\
\geq &\;
\sqrt{\mu}\(1-\frac{(1-\sqrt{\mu})^2}{(1+\mu)}\)\\
=&\;
\frac{2\mu}{(1+\mu)}
>
H(e^{i\theta}w).
\end{aligned}
\end{equation*}
\end{proof}


By the Cauchy integral formula and Theorem \ref{T:gaussian-bound-for-bargmann},
it follows that
\begin{equation*}
\begin{aligned}
\abs{\mathcal{P}_k(F)(w)}
=&\;
\frac{1}{k!} \abs{(D_w)^k(F)(0)}\\
=&\;
\frac{1}{k!} \abs{\(\frac{\partial}{\partial \xi}\)^k (F(\xi w))(0)}\\
=&\;
\frac{1}{k!} \abs{\frac{k!}{2\pi i}
\int_{C_r} \frac{F(\xi w)}{\xi^{k+1}}\, d\xi}\\
\leq &\;
\frac{1}{2\pi}\int_{C_r} \frac{\abs{F(\xi w)}}{\abs{\xi}^{k+1}}\, \abs{d\xi}\\
\leq &\;
\frac{C}{2\pi}\int_{C_r} \frac{e^{H(\xi w)/4}}{\abs{\xi}^{k+1}}\, \abs{d\xi}\\
\leq &\;
\frac{2C}{\pi}\int_0^{\pi/2} \frac{e^{H(re^{i\theta} w)/4}}{r^k}\, d\theta\\
=&\;
\frac{2C}{\pi r^k}\int_0^{\pi/2} e^{r^2 H(e^{i\theta} w)/4}\, d\theta
\end{aligned}
\end{equation*}
for all $r>0$.

Optimizing with respect to $r$, we get $r=\sqrt{\frac{2k}{\sqrt{\mu}}}$.
Then
\begin{equation}\label{E:one-dimensional-heht}
\abs{\mathcal{P}_k(F)(w)}
\leq
\(\frac{\sqrt{\mu}}{2k}\)^{k/2} \frac{2C}{\pi}
\int_0^{\pi/2} e^{k H(e^{i\theta}w)/{(2\sqrt{\mu})}}\,d\theta
\end{equation}

If $\sin(2d([w],Q)) \leq a$, then by equation (\ref{E:one-dimensional-heht}) and
Corollary \ref{L:parabola-bound} it follows that
\begin{equation*}
\begin{aligned}
\abs{\mathcal{P}_k(F)(w)}
\leq&\;
\(\frac{\sqrt{\mu}}{2k}\)^{k/2} \frac{2C}{\pi}
\int_0^{\pi/2} e^{k P_w(\theta)/{(2\sqrt{\mu}})}\,d\theta\\
\leq &\;
\(\frac{e\sqrt{\mu}}{2k}\)^{k/2} \frac{2C}{\pi}
\int_0^{\pi/2} 
e^{-\frac{8k\(1-\cos{(2d([w],Q))}\)}{\pi^2}\(\theta-\frac{\pi}{4}\)^2}\,d\theta\\
\leq &\;
\(\frac{e\sqrt{\mu}}{2k}\)^{k/2} \frac{2C}{\pi}
\sqrt{\frac{\pi^3}{8k\(1-\cos(2d([w],Q))\)}}\\
=&\;
\(\frac{e\sqrt{\mu}}{2k}\)^{k/2}
\frac{C\sqrt{\pi}}
{\sqrt{2k(1-\cos{(2d([w],Q))}}}\\
=&\;
\(\frac{e\sqrt{\mu}}{2k}\)^{k/2}
\frac{C\sqrt{\pi}}
{2\sqrt{k}\sin{(d([w],Q))}}.
\end{aligned}
\end{equation*}


If $\sin(2d([w],Q))>a$, then by equation (\ref{E:one-dimensional-heht}) and
Corollary \ref{L:parabola-bound} it follows that
\begin{equation}\label{E:outer-circle}
\begin{aligned}
\abs{\mathcal{P}_k(F)(w)}
=&\;
\(\frac{\sqrt{\mu}}{2k}\)^{k/2} \frac{2C}{\pi}
\int_0^{\pi/2} e^{k P_w(\theta)/{(2\sqrt{\mu}})}\,d\theta\\
\leq &\;
\(\frac{e\sqrt{\mu}}{2k}\)^{k/2} \frac{2C}{\pi}
\int_0^{\pi/2}
e^{-\frac{8k(1-\sqrt{\mu})^2}{\pi^2(1+\mu)} \(\theta-\frac{\pi}{4}\)^2}\,d\theta\\
\leq &\;
\(\frac{e\sqrt{\mu}}{2k}\)^{k/2} \frac{2C}{\pi}
\sqrt{\frac{\pi^3(1+\mu)}{8k(1-\sqrt{\mu})^2}}\\
=&\;
\(\frac{e\sqrt{\mu}}{2k}\)^{k/2}
\frac{C \sqrt{\pi(1+\mu)}}{(1-\sqrt{\mu})\sqrt{2k}}.
\end{aligned}
\end{equation}

Since the value of $\abs{\mathcal{P}_k(F)(w)}$ only depends on $L\in \C P^{n-1}$
such that $w\in L$, we may write
$\abs{\mathcal{P}_k(F)(w)}= \abs{\mathcal{P}_k(F)(L)}$.
Therefore
\begin{equation}\label{E:sphere-to-projective-space}
\norm{\mathcal{P}_k(F)}_{S^{2n-1}}^2= 2\pi
\int_{\C P^{n-1}} \abs{\mathcal{P}_k(F)(L)}^2\,d\lambda(L),
\end{equation}
where $\lambda$ is the Riemannian measure on $\C P^{n-1}$.

For $A\in O(n,\R)$, define $f_A:\C \to \C$ by
\begin{equation*}
f_A(z)= \mathcal{P}_k(F)\([A^{-1}\Theta(z)]\), \quad z\in \C,
\end{equation*}
where $\Theta(z)=\begin{bmatrix}
\frac{1}{\sqrt{1+\abs{z}^2}}\\
\frac{z}{\sqrt{1+\abs{z}^2}}\\
0\\
\vdots\\
0
\end{bmatrix}$.
Then the function $\(1+\abs{z}^2\)^{k/2}f_A(z)=\mathcal{P}_k(F)(1,z,0,\dots,0)$
is holomorphic.

Let $z\in \C$ be such that $\sin(2d(\Theta(z),\Theta(i)))< a$. Then
\begin{equation}\label{E:f_A-bound}
\begin{aligned}
\abs{f_A(z)}
=&\;
\abs{\mathcal{P}_k(F)\(A^{-1}\Theta(z)\)}\\
\leq &\;
\frac{C\sqrt{\pi}}{2\sqrt{k}} \(\frac{e\sqrt{\mu}}{2k}\)^{k/2}
\frac{1}{\sin{(d(A^{-1}\Theta(z),Q))}}\\
= &\;
\frac{C\sqrt{\pi}}{2\sqrt{k}} \(\frac{e\sqrt{\mu}}{2k}\)^{k/2}
\frac{1}{\sin{(d(\Theta(z),Q))}}\\
= &\;
\frac{C\sqrt{\pi}}{2\sqrt{k}} \(\frac{e\sqrt{\mu}}{2k}\)^{k/2}
\frac{1}{\sin{(d(\Theta(z),\Theta(i)))}}.
\end{aligned}
\end{equation}

For $k=2,3,\dots$, let $S_k=\{z\in \C\st \sin{(d(\Theta(z),\Theta(i)))}=1/k\}$.
Choose $k$ large enough so that $\frac{1}{k} <a$.
It follows from \eqref{E:f_A-bound} that $\abs{f_A(\cdot)}$ is bounded by
\begin{equation*}
\frac{C\sqrt{\pi}}{2\sqrt{k}} \(\frac{e\sqrt{\mu}}{2k}\)^{k/2}k
\end{equation*}
on $S_k$.
Observe that $S_k$ intersects the imaginary axis in the points
\begin{equation*}
\(\frac{k^2\pm 2\sqrt{k^2-1}}{k^2-2}\)i,
\end{equation*}
and the function $(1+\abs{z}^2)$ restricted to $S_k$ takes a maximum value
at $z= \(\frac{k^2+2\sqrt{k^2-1}}{k^2-2}\)i$ and minimum value at
$z=\(\frac{k^2 - 2\sqrt{k^2-1}}{k^2-2}\)i$.
It follows that if $z\in S_k$, then
\begin{equation*}
(1+\abs{z}^2)^{k/2}\abs{f_A(z)} \leq
\frac{C\sqrt{\pi k}}{2} \(\frac{e\sqrt{\mu}}{2k}\)^{k/2}
\(1+\(\frac{k^2+2\sqrt{k^2-1}}{k^2-2}\)^2\)^{\frac{k}{2}}.
\end{equation*}
Let $\tilde{\Sigma}_k=\{z\in \C \st \sin{(d(\Theta(z),\Theta(i)))}\leq 1/k\}$.
Since $(1+\abs{z}^2)^{k/2}f_A(z)$ is entire, it follows from the maximum modulus
principle that if $z\in \tilde{\Sigma}_k$, then
\begin{equation*}
(1+\abs{z}^2)^{k/2}\abs{f_A(z)} \leq
\frac{C\sqrt{\pi k}}{2}
\(\frac{e\sqrt{\mu}}{2k}\)^{k/2}
\(1+\(\frac{k^2+2\sqrt{k^2-1}}{k^2-2}\)^2\)^{\frac{k}{2}},
\end{equation*}
and therefore if $z\in \tilde{\Sigma}_k$, then
\begin{equation}\label{E:f_A}
\begin{aligned}
\abs{f_A(z)}
\leq &\;
\(1+\(\frac{k^2-2\sqrt{k^2-1}}{k^2-2}\)^2\)^{-\frac{k}{2}}
\frac{C\sqrt{\pi k}}{2}
\(\frac{e\sqrt{\mu}}{2k}\)^{k/2}
\(1+\(\frac{k^2+2\sqrt{k^2-1}}{k^2-2}\)^2\)^{\frac{k}{2}}\\
=&\;
\frac{C\sqrt{\pi k}}{2} \(\frac{e\sqrt{\mu}}{2k}\)^{k/2}
\(\frac{k^2+2\sqrt{k^2-1}}{k^2-2}\)^k.
\end{aligned}
\end{equation}

If $w\in \C^n$ is such that $\sin(d([w],Q))< 1/k$, then by
Lemma \ref{L:focal-set-of-Q},
$\{\Re(w), \Im(w)\}$ is linearly independent, and so
by Lemma \ref{L:reduction-to-two}, there exists
$A\in \operatorname{O}(n,\R)$ and $z\in \C$ such that
$[w] = [A^{-1}\Theta(z)]$ with
$\sin(d(\Theta(z),\Theta(i)))=\sin(d([w],Q))< 1/k$, and so
\begin{equation*}
\begin{aligned}
\abs{\mathcal{P}_k(F)([w])}
=&\;
\abs{\mathcal{P}_k(F)([A^{-1}\Theta(z)])}\\
=&\;
\abs{f_A(z)}\\
\leq &\;
\frac{C\sqrt{\pi k}}{2}
\(\frac{e\sqrt{\mu}}{2k}\)^{k/2} \(\frac{k^2+2\sqrt{k^2-1}}{k^2-2}\)^k.
\end{aligned}
\end{equation*}

Let $\nu$ denote the normal bundle of $Q$ in $\C P^{n-1}$, $dV$ the volume
element in $\nu$, $\exp_{\nu} : \nu \to \C P^{n-1}$ the corresponding
exponential map, and $\vartheta_X(s)$ the infinitesimal change of volume
function of $Q$ in the direction of the unit vector $X$ (see
\cite[\S3.2]{tubes}). By \cite [33.2.2]{Burago},
\begin{equation*}
dV(y,sX) = s\,ds \,d\sigma(X) \,d\xi(y),
\end{equation*}
where $d\sigma$ and $d\xi$ are the volume elements of $S^1$ and $Q$
respectively.
Since $\C P^{n-1}$ is compact and $\vartheta$ is a
continuous map, we have an upper bound $E$ for $\vartheta$.
Let $\Sigma_k= \{L\in \C P^{n-1}\st \sin(d(L,Q))\leq 1/k\}$.
By the ML estimate,
\begin{equation*}
\begin{aligned}
\int_{\Sigma_k}\abs{\mathcal{P}_k(F)(L)}^2\,d\lambda(L)
\leq &\;
\frac{C^2 \pi k}{4}
\(\frac{e\sqrt{\mu}}{2k}\)^{k} \(\frac{k^2+2\sqrt{k^2-1}}{k^2-2}\)^{2k}
\int_{\Sigma_k} d\lambda(L)\\
=&\;
\frac{C^2 \pi k}{4}
\(\frac{e\sqrt{\mu}}{2k}\)^{k} \(\frac{k^2+2\sqrt{k^2-1}}{k^2-2}\)^{2k}
\int_Q \int_{S^1} \int_0^{\sin^{-1}\(\frac1k\)}
\vartheta_X(s) s\,ds\,d\sigma(X)\,d\xi(y)\\
\leq &\;
\frac{C^2 E\pi k}{4}
\(\frac{e\sqrt{\mu}}{2k}\)^{k} \(\frac{k^2+2\sqrt{k^2-1}}{k^2-2}\)^{2k}
\operatorname{Area}(Q) 2\pi \int_0^{\sin^{-1}\(\frac1k\)} s\,ds\\
=&\;
\frac{C^2 E\pi^2 k}{4}
\(\frac{e\sqrt{\mu}}{2k}\)^{k} \(\frac{k^2+2\sqrt{k^2-1}}{k^2-2}\)^{2k}
\operatorname{Area}(Q) \(\sin^{-1}\(\frac1k\)\)^2\\
= &\;
O\(\frac{1}{k} \(\frac{e\sqrt{\mu}}{2k}\)^{k}\).
\end{aligned}
\end{equation*}

Let $\tilde{a}$ denote $\sqrt{\frac{1-\sqrt{1-a^2}}{2}}$.
Let $A(k,a)=\{[w]\in \C P^{n-1} \st \frac{1}{k} < \sin\(d([w],Q)\)<\tilde{a}\}$.
Then
\begin{equation*}
\begin{aligned}
\int_{A(k,a)}\abs{\mathcal{P}_k(F)\([w]\)}^2\,d\lambda([w])
\leq &\;
\frac{C^2 \pi}{4k} \(\frac{e\sqrt{\mu}}{2k}\)^{k}
\int_{A(k,a)} {\sin\(d([w],Q)\)}^{-2}\,d\nu([w])\\
=&\;
\frac{C^2 \pi}{4k} \(\frac{e\sqrt{\mu}}{2k}\)^{k}
\int_Q \int_{S^1} \int_{\sin^{-1}\(\frac1k\)}^{\sin^{-1}\(\tilde{a}\)}
\frac{\vartheta_X(s) s}{\sin^2{s}}\,ds\,d\sigma(X)\,d\xi(y)\\
\leq &\;
\frac{C^2 E \pi^2\operatorname{Area}(Q)}{2k} \(\frac{e\sqrt{\mu}}{2k}\)^{k}
\int_{\sin^{-1}\(\frac1k\)}^{\sin^{-1}\(\tilde{a}\)}\frac{s}{\sin^2{s}}\,ds\\
= &\;
O\(\frac{1}{k} \(\frac{e\sqrt{\mu}}{2k}\)^{k} \operatorname{log}(k)\).
\end{aligned}
\end{equation*}

It follows from \eqref{E:outer-circle} that
\begin{equation*}
\begin{aligned}
\int_{\sin\(2d([w],Q)\)>a}\abs{\mathcal{P}_k(F)\([w]\)}^2\,d\lambda([w])
\leq &\;
\(\frac{e\sqrt{\mu}}{2k}\)^k
\frac{C^2 \pi(1+\mu)}{2k(1-\sqrt{\mu})^2} \operatorname{Area}(\C P^{n-1})\\
= &\;
O\(\frac{1}{k} \(\frac{e\sqrt{\mu}}{2k}\)^k\).
\end{aligned}
\end{equation*}

Therefore, by Corollary \ref{C:tubular-of-Q},
\begin{equation*}
\begin{aligned}
\int_{\C P^{n-1}} \abs{\mathcal{P}_k(F)([w])}^2\,d\lambda([w])
=&\;
\(\int_{\Sigma_k} + \int_{A(k,a)} + \int_{\sin\(2d([w],Q)\)>a} \)
\abs{\mathcal{P}_k(F)([w])}^2\,d\lambda([w])\\
= &\;
O\(\frac{1}{k} \(\frac{e\sqrt{\mu}}{2k}\)^{k} \operatorname{log}(k)\).
\end{aligned}
\end{equation*}

It follows from Lemma \ref{L:Fock-norm}, equation
\eqref{E:sphere-to-projective-space} and Stirling's formula that
\begin{equation*}
\begin{aligned}
\norm{\mathcal{P}_k(F)}_{\F_n}^2
=&\;
\frac{2^k\Gamma(k+n)}{\pi^{(n/2-1)}}
\int_{\C P^{n-1}} \abs{\mathcal{P}_k(F)([w])}^2\,d\lambda([w])\\
= &\;
\frac{2^k\sqrt{2\pi(k+n-1)}}{\pi^{(n/2-1)}} \(\frac{k+n-1}{e}\)^{k+n-1}
O\(\frac{1}{k} \(\frac{e\sqrt{\mu}}{2k}\)^{k} \operatorname{log}(k)\)\\
= &\;
O\((k+n-1)^{k+n-1/2} k^{-(k+1)} {\mu}^{k/2} \operatorname{log}(k)\)\\
= &\;
O\(k^{\(\frac{2n-3}{2}\)} {\mu}^{k/2} \operatorname{log}(k)\).
\end{aligned}
\end{equation*}

\section{Decay of Hermite coefficients}\label{S:coefficients}

Let $a\in (0,1)$ and $f\in E(a)$.
Let $c_\alpha=\frac{1}{\alpha!}\(\left.\frac{\partial}{\partial w}\)^\alpha\right|_{w=0} \mathcal{B}f$.
Observe that
\begin{equation}\label{E:Hermitecoeff}
\begin{aligned}
\< f, \Phi_{\alpha} \> &=\; \< \mathcal{B}f, \mathcal{B}\Phi_{\alpha} \>\\
&=\; \int \int \( \sum_{\abs{\zeta}} c_{\zeta} w^{\zeta}\) 
\bar{\( \frac{w^{\alpha}}{\sqrt{2^{\abs{\alpha}}\alpha!\pi^{n/2}}}\)} 
e^{-(r_1^2+\dots+r_n^2)/2} du \, dv\\
&=\; \frac{c_{\alpha}}{\sqrt{2^{\abs{\alpha}}\alpha!\pi^{n/2}}} 
\prod_{m=1}^{n}\int \int r_m^{2\alpha_m} e^{-r_m^2/2} \, 
\frac{du_m \, dv_m}{(4\pi)^{n/2}}\\
&=\; \sqrt{2^{\abs{\alpha}}\alpha!\pi^{n/2}} c_{\alpha}.
\end{aligned}
\end{equation}

\subsection{Proof of Theorem \ref{T:crude-estimate}}

By Theorem \ref{T:gaussian-bound-for-bargmann},
\begin{equation*}
\abs{\mathcal{B}f(w)}
\le C \exp\(\frac{\sqrt{\mu}}{4}\norm{w}^2\), \qquad w\in\C^n.
\end{equation*}
The Cauchy estimates (\cite[Proposition 3]{RN}) give
\begin{equation*}
\abs{c_{\alpha}} \le C \prod_{j=1}^{n}\exp\(\frac{\sqrt{\mu}}{4}r_j^2\) 
r_j^{-\alpha_j}, \qquad r_1, \dots, r_n \in (0,\infty).
\end{equation*}
Since the right hand side in the above inequality is minimized when
$r_j=\sqrt{\frac{2\alpha_j}{\sqrt{\mu}}}$, $j=1,\dots, n$, it follows
that
\begin{equation*}
\abs{c_{\alpha}} \le C\, \(\prod_{j=1}^{n}\alpha_j^{-\alpha_j/2}\)
\(\frac{\sqrt{\mu}e}{2}\)^{\abs{\alpha}/2}.
\end{equation*}
Therefore by equation \eqref{E:Hermitecoeff}, we obtain
\begin{equation*}
\abs{\< f, \Phi_{\alpha} \>}\le C \pi^{n/4} 2^{\abs{\alpha}/2}
 \sqrt{\alpha!}\(\prod_{j=1}^{n}\alpha_j^{\alpha_j/2}\)
\(\frac{\sqrt{\mu}e}{2}\)^{\abs{\alpha}/2}.
\end{equation*}
Thus, by Stirling's formula, we get
\begin{equation}\label{E:crudeestimate}
\< f, \Phi_{\alpha} \> = O\(\prod_{j=1}^n\alpha_j^{1/4}
\(\frac{1-a}{1+a}\)^{\abs{\alpha}/4}\).
\end{equation}

\subsection{Proof of Theorem \ref{T:coefficients}}

For $\alpha = (\alpha_1, \alpha_2)\in (\N\cup\{0\})^2$,
define $\gamma_{\alpha}:[0,2\pi]^2\to \C^2$ by
\begin{equation*}
\gamma_{\alpha}(t_1,t_2)=\(\sqrt{\frac{2\alpha_1}{\sqrt{\mu}}}e^{it_1},
                        \sqrt{\frac{2\alpha_2}{\sqrt{\mu}}}e^{it_2}\),
\end{equation*}
and $\phi_{\alpha}:[0,2\pi]^2 \to \R$ by
\begin{equation*}
\phi_{\alpha}(t_1,t_2)= H(\gamma_{\alpha}(t_1,t_2)).
\end{equation*}
Observe that $\phi_\alpha$ attains its maximum on the set
\begin{equation*}
C_\alpha= 
\{(t_1, t_2) \in [0,2\pi]^2 \st \alpha_1 \cos2 t_1 + \alpha_2 \cos2 t_2=0 \}.
\end{equation*}

\begin{lem}\label{L:implicit}
If $\alpha_1\ne\alpha_2$ then $C_\alpha$ is a smooth curve ($1$-manifold)
of length at most $8\sqrt{2}\pi$.
\end{lem}


\begin{proof}
Without loss of generality, assume that $\alpha_1<\alpha_2$.
Then $-\frac{\alpha_1}{\alpha_2}\cos2\eta_1 \in (-1,1)$, $\eta_1\in \R$;
therefore we may define
\begin{equation*}
\begin{aligned}
\psi_1(\eta_1)
=&\; 
\frac{1}{2}\cos^{-1}\(-\frac{\alpha_1}{\alpha_2}\cos2\eta_1\),\\
\psi_2(\eta_1)
=&\; 
\pi-\frac{1}{2}\cos^{-1}\(-\frac{\alpha_1}{\alpha_2}\cos2\eta_1\),\\
\psi_3(\eta_1)
=&\; 
\pi+\frac{1}{2}\cos^{-1}\(-\frac{\alpha_1}{\alpha_2}\cos2\eta_1\),
\qquad{\text{and}}\\
\psi_4(\eta_1)
=&\;
2\pi-\frac{1}{2}\cos^{-1}\(-\frac{\alpha_1}{\alpha_2}\cos2\eta_1\).
\end{aligned}
\end{equation*}
Then $\psi_j:\R\to \(\frac{(j-1)\pi}{2},\frac{j\pi}{2}\)$,
$1\leq j\leq4$, are periodic and smooth.
Since $\alpha_1\cos 2\eta_1 +\alpha_2\cos 2\psi_j(\eta_1) = 0$,
it follows that $(\eta_1,\psi_j(\eta_1))\in C_\alpha$, $\eta_1\in\R$,
$1\le j\le 4$.
On the other hand, if $(\eta_1, \eta_2)\in C_\alpha$, then
$\cos(2\eta_2)=-\frac{\alpha_1}{\alpha_2}\cos(2\eta_1)$, whence
\begin{equation*}
2\eta_2\in \[\cos^{-1}\(-\frac{\alpha_1}{\alpha_2}\cos(2\eta_1)\)+2\pi\Z\]\cup
\[-\cos^{-1}\(-\frac{\alpha_1}{\alpha_2}\cos(2\eta_1)\)+2\pi\Z\],
\end{equation*}
and hence,
\begin{equation*}
\begin{aligned}
\eta_2
\in&\; [(\psi_1(\eta_1)+\pi\Z)\cup (-\psi_1(\eta_1)+\pi\Z)]\cap[0,2\pi)\\
=&\; \{\psi_j(\eta_1) \st 1\le j\le 4\}.
\end{aligned}
\end{equation*}
Therefore,
$C_\alpha=\{(\eta_1,\psi_j(\eta_1))\st \eta_1\in[0,2\pi), 1\leq j\leq4\}$
is the union of disjoint smooth graphs, and hence $C_\alpha$ is smooth.
Observe that
\begin{equation*}
\psi_j^{\prime}(\eta_1) = \frac{\pm\alpha_1\sin2\eta_1}{\alpha_2\sin2\psi(\eta_1)}
\in (-1,1).
\end{equation*}
Therefore
\begin{equation*}
\begin{aligned}
\int_{C_\alpha} d\eta
=&\;
\sum_{j=1}^4\int_{0}^{2\pi} \sqrt{1+\psi_j^{\prime}(\eta_1)^2} \,d\eta_1\\
\leq &\;
\sum_{j=1}^4\int_{0}^{2\pi} \sqrt{2} \,d\eta_1\\
= &\; 8\sqrt{2}\pi.
\qedhere
\end{aligned}
\end{equation*}
\end{proof}

\begin{lem}
Let $\nu$ denote a unit normal vector field to the hypersurface $C_\alpha$
of $\R^2$.  Then
\begin{equation*}
\abs{\frac{\partial^2\phi_\alpha}{\partial\nu^2}} \ge
\frac{4\abs{\alpha_1^2-\alpha_2^2}}{\sqrt{\mu}\abs{\alpha}}.
\end{equation*}
\end{lem}

\begin{proof}
Let $(\eta_2,\eta_2)\in C_\alpha$.
Since $C_\alpha$ is the critical set of $\phi_\alpha$ and it has codimension
one, it follows that
\begin{equation*}
\begin{aligned}
\abs{\frac{\partial^2\phi_\alpha}{\partial\nu^2}}
=&\; \abs{\Delta\phi_\alpha}\\
=&\; \frac{4}{\sqrt{\mu}\abs{\alpha}}(\alpha_1^2\sin^2 2\eta_1 + \alpha_2^2\sin^2 2\eta_2)\\
\ge&\; \frac{4\abs{\alpha_1^2-\alpha_2^2}}{\sqrt{\mu}\abs{\alpha}}.
\qedhere
\end{aligned}
\end{equation*}
\end{proof}
Fix $\beta=(\beta_1,\beta_2)\in (\N\cup \{0\})^2$ such that $\beta_1\neq\beta_2$.
Let $\alpha=k\beta$, $k\in\N$.  By \cite[Theorem A.1]{ML},
\begin{equation*}
\begin{aligned}
\abs{c_{\alpha}}
\leq&\;
\frac{1}{4\pi^2}\int_{\gamma_{\alpha}}\frac{\abs{\mathcal{B}f(w_1,w_2)}}
{\abs{w_1}^{\alpha_1+1}\abs{w_2}^{\alpha_2+1}}\,\abs{dw_1}\,\abs{dw_2}\\
=&\;
\frac{\alpha_1^{-\alpha_1/2}\alpha_2^{-\alpha_2/2}}{4\pi^2}
\(\frac{\sqrt{\mu}}{2}\)^{\abs{\alpha}/2} \int_0^{2\pi}\int_0^{2\pi}
\abs{\mathcal{B}f\(\sqrt{\frac{2\alpha_1}{\sqrt{\mu}}}e^{it_1},
\sqrt{\frac{2\alpha_2}{\sqrt{\mu}}}e^{it_2}\)}\,dt_1\,dt_2\\
\leq &\;
\frac{C\alpha_1^{-\alpha_1/2}\alpha_2^{-\alpha_2/2}}{4\pi^2}
\(\frac{\sqrt{\mu}}{2}\)^{\abs{\alpha}/2} \int_0^{2\pi}\int_0^{2\pi}
e^{\phi_\alpha(t_1,t_2)/4}\,dt_1\,dt_2\\
= &\;
\frac{Ck^{-k\abs{\beta}/2}\beta_1^{-k\beta_1/2}\beta_2^{-k\beta_2/2}}{4\pi^2}
\(\frac{\sqrt{\mu}}{2}\)^{k\abs{\beta}/2} \int_0^{2\pi}\int_0^{2\pi}
e^{k\phi_\beta(t_1,t_2)/4}\,dt_1\,dt_2\\
\sim &\;
\frac{Ck^{-k\abs{\beta}/2}\beta_1^{-k\beta_1/2}\beta_2^{-k\beta_2/2}}{4\pi^2}
\(\frac{\sqrt{\mu}}{2}\)^{k\abs{\beta}/2}
e^{k\abs{\beta}/2} \int_{C_\beta}
\abs{\frac{\partial^2\phi_{k\beta}}{\partial\nu^2}}^{-1/2}\,d\eta\\
=&\;
\frac{C\beta_1^{-k\beta_1/2}\beta_2^{-k\beta_2/2}}{4\pi^2}
\(\frac{e\sqrt{\mu}}{2k}\)^{k\abs{\beta}/2}
\frac{4\sqrt{2}\pi\abs{\beta}^{1/2}\mu^{1/4}}
{k^{1/2}\sqrt{\abs{\beta_1^2-\beta_2^2}}}.
\end{aligned}
\end{equation*}

When $\beta_1 = \beta_2$ the set $C_{\beta}$ has eight singular points:
$s_1=(0,\pi/2)$, $s_2=(0,3\pi/2)$, $s_3=(\pi/2,0)$, $s_4=(\pi/2,\pi)$,
$s_5=(\pi,\pi/2)$, $s_6=(\pi,3\pi/2)$, $s_7=(3\pi/2,0)$, and $s_8=(3\pi/2,\pi)$.

\begin{lem}
$\abs{x^2-y^2}\le\abs{\cos2x-\cos2y}$ on a neighborhood of $(0,0)$.
\end{lem}

\begin{proof}
Since $\abs{\arcsin'}\le\sqrt{2}$ on $(-1/\sqrt{2}, 1/\sqrt{2})$, the mean
value theorem implies
$$
\begin{aligned}
\abs{x^2-y^2}
  =&\; \abs{x-(-y)}\abs{x-y}\\
  =&\; \abs{\arcsin(\sin x) - \arcsin(-\sin y)}
       \abs{\arcsin(\sin x) - \arcsin(\sin y)}\\
\le&\; 2 \abs{\sin x + \sin y}\abs{\sin x - \sin y}\\
  =&\; \abs{\cos 2x - \cos 2y},
\end{aligned}
$$
when $x,y\in (-\pi/4,\pi/4)$.
\end{proof}

\begin{lem}
Let $\beta\in (\N\cup \{0\})^2$ be such that $\beta_1=\beta_2$. Then
there exists $\epsilon_1>0$ such that
\begin{equation*}
\int_{B_{\epsilon_1}(s_1)} e^{k\phi_\beta(t)/4}\, dt
= O\(e^{k\beta_1} k^{-1/2} \log k\),
\end{equation*}
where $B_{\epsilon_1}(s_1)$ is the ball of radius $\epsilon_1$ centered at $s_1$.
\end{lem}

\begin{proof}

From the previous lemma and the fact that for small $x$,
$\sqrt{1-x^2}\le(1-\frac{x^2}{2})$, there exists $\epsilon_1>0$ such that
\begin{equation*}
\begin{aligned}
\int_{B_{\epsilon_1}(s_1)} e^{k\phi_\beta(t)/4}\, dt
=&\;
\int_{B_{\epsilon_1}(s_1)} e^{k\beta_1\sqrt{1-\frac{1}{4}(\cos(2t_1)+\cos(2t_2))^2}}\,dt_1\,dt_2\\
=&\;
\int_{B_{\epsilon_1}(0)} e^{k\beta_1\sqrt{1-\frac{1}{4}(\cos(2t_1)-\cos(2t_2))^2}} \,dt_1\,dt_2\\
\le&\;
\int_{B_{\epsilon_1}(0)} e^{k\beta_1\sqrt{1-\frac{1}{4}(t_1^2-t_2^2)^2}} \,dt_1\,dt_2\\
\le&\;
e^{k\beta_1}\int_{B_{\epsilon_1}(0)}e^{-\frac{1}{8}k\beta_1 \(t_1^2 - t_2^2\)^2} \,dt_1\,dt_2\\
\le&\;
C e^{k\beta_1} \int_0^{\frac{\pi}{2}} \int_0^{\epsilon_1}
e^{-\frac{1}{8}k\beta_1 \, r^4 \cos^2 2\Theta} r\,dr\,d\Theta\\
\le&\;
C e^{k\beta_1} \int_0^{\frac{\pi}{2}} 
\int_0^{\frac{\epsilon_1^2\sqrt{k\beta_1}\cos 2\Theta}{2\sqrt{2}}}
e^{-t^2} \frac{\sqrt{2}dt}{\sqrt{k\beta_1}\cos 2\Theta} \,d\Theta\\
=&\;
C e^{k\beta_1} \[\int_0^{\frac{\pi}{4}-\epsilon} +
\int_{\frac{\pi}{4}-\epsilon}^{\frac{\pi}{4}+\epsilon} + 
\int_{\frac{\pi}{4}+\epsilon}^{\frac{\pi}{2}}\]
\int_0^{\frac{\epsilon_1^2\sqrt{k\beta_1}\cos 2\Theta}{2\sqrt{2}}}
e^{-t^2} \frac{\sqrt{2}dt}{\sqrt{k\beta_1}\cos 2\Theta} \,d\Theta\\
\le&\;
C e^{k\beta_1} \[2\epsilon + 2\int_0^{\frac{\pi}{4}-\epsilon} 
\int_0^{\infty} e^{-t^2}\frac{\sqrt{2}dt}{\sqrt{k\beta_1}\cos 2\Theta}\,d\Theta\]\\
\le&\;
C e^{k\beta_1} \[2\epsilon + \frac{\sqrt{2\pi}}{\sqrt{k\beta_1}}
\int_0^{\frac{\pi}{4}-\epsilon} \sec2\Theta \,d\Theta\]\\
\le&\;
C e^{k\beta_1} \(2\epsilon -  \frac{\sqrt{2\pi}}{\sqrt{k\beta_1}}\log \epsilon\),
\end{aligned}
\end{equation*}
for some $\epsilon>0$.
Putting $\epsilon = \frac{1}{\sqrt{k}}$, we get
\begin{equation*}
\int_{B_{\epsilon_1}(s_1)} e^{k\phi_\beta(t)/4}\, dt
= O\(e^{k\beta_1} k^{-1/2} \log k\).
\end{equation*}
\end{proof}
Similarly there exist $\epsilon_j>0$, $j=2,3,\dots 8$, such that
\begin{equation*}
\int_{B_{\epsilon_j}(s_j)} e^{k\phi_\beta(t)/4}\, dt = O\(e^{k\beta_1} k^{-1/2} \log k\).
\end{equation*}
Let $U= \bigcup_{j=1}^8 B_{\epsilon_j}(s_j)$. Then
\begin{equation*}
\int_{U} e^{k\phi_\beta(t)/4}\, dt = O\(e^{k\beta_1} k^{-1/2} \log k\).
\end{equation*}

Let $\nu$ be a unit vector field normal to the non-singular part of $C_\beta$.
Then
\begin{equation*}
\abs{\frac{\partial^2\phi_\beta}{\partial\nu^2}}
=
\frac{2\beta_1}{\sqrt{\mu}}(\sin^2 2\eta_1 + \sin^2 2\eta_2)
\geq \frac{2\beta_1A}{\sqrt{\mu}} \qquad \text{on $C_\beta\setminus U$},
\end{equation*}
for some $A>0$.
By \cite[Theorem A.1]{ML},
\begin{equation*}
\int_{[0,2\pi]^2 \setminus U} e^{k\phi_\beta(t)/4}\, dt=O\(e^{k\beta_1} k^{-1/2}\).
\end{equation*} 
Therefore,
\begin{equation*}
\int_{[0,2\pi]^2} e^{k\phi_\beta(t)/4}\, dt = O\(e^{k\beta_1} k^{-1/2} \log k\),
\end{equation*}
and hence if $\beta_1 = \beta_2$, we get
\begin{equation*}
\abs{c_{k\beta}} \le 
C\beta_1^{-k\beta_1} k^{-1/2} \log k 
\,e^{k\beta_1}\(\frac{\sqrt{\mu}}{2k}\)^{k\beta_1}.
\end{equation*}
By equation (\ref{E:Hermitecoeff}) and the estimates for $\abs{c_{k\beta}}$,
we get
\begin{equation*}
\abs{\< f, \Phi_{k\beta} \>} \le 
\begin{cases}
C 2^{k\abs{\beta}/2} \sqrt{(k\beta)!} \beta_1^{-k\beta_1/2}
\beta_2^{-k\beta_2/2} k^{-1/2}
\(\frac{\sqrt{\mu}e}{2k}\)^{k\abs{\beta}/2}, 
\quad \text{if} \,\,\beta_1\neq\beta_2\\
C 2^{k\abs{\beta}/2} \sqrt{(k\beta)!} \beta_1^{-k\beta_1} 
k^{-1/2} \log k 
\,e^{k\beta_1}\(\frac{\sqrt{\mu}}{2k}\)^{k\beta_1}, 
\quad \text{if} \,\,\beta_1 = \beta_2.
\end{cases}
\end{equation*}
Therefore, by Stirling's formula for large $k$, we conclude that
if $\beta_1\neq\beta_2$, then
\begin{equation*}
\< f, \Phi_{k\beta} \> = 
O\[\(\(\frac{1-a}{1+a}\)^{\abs{\beta}}\)^{k/4}\],
\end{equation*}
and if $\beta_1 = \beta_2$, then
\begin{equation*}
\< f, \Phi_{k\beta} \> = 
O\[\log k\(\(\frac{1-a}{1+a}\)^{\abs{\beta}}\)^{k/4}\].
\end{equation*}

\section{Confinement}\label{S:confinement}


We take the symplectic group $\operatorname{Sp}(2n,\R)$ to be the group of
all $\R$-linear operators on $\C^n$ which preserve the imaginary part of the
Hermitian inner product.  Then the unitary group $\operatorname{U}(n)$
is naturally a subgroup of $\operatorname{Sp}(2n,\R)$.
Let $p:\operatorname{Mp}(2n,\R)\to \operatorname{Sp}(2n,\R)$ denote the
double covering map from the metaplectic group to the symplectic group,
and let $\omega:\operatorname{Mp}(2n,\R)\to\BH$ denote the metaplectic
representation.  Let
$\widetilde{\operatorname{U}(n)}=p^{-1}(\operatorname{U}(n))$.

\begin{thm}\label{T:confinement}
If $\psi\in E(\tanh 2\gamma)$ and $\delta<\gamma$ then for all
$T\in\widetilde{\operatorname{U}(n)}$, we have
\begin{equation*}
\omega(T)\psi \in E(\tanh \delta).
\end{equation*}
\end{thm}

\begin{proof}
Let $T\in\widetilde{\operatorname{U}(n)}$.
It is proved in \cite{fhrz} that there exist $U,V\in\operatorname{O}(n,\R)$
and a diagonal matrix $D \in \operatorname{U}(n)$ such that $p(T)=UDV$.

Observe that if $U\in\operatorname{O}(n,\R)$ then
$\omega(U)\psi=\psi\circ U^{-1}$.
Since $E(a)$ is invariant under orthogonal transformations, it follows
that $\omega(p^{-1}(\operatorname{O}(n,\R)))$ preserves $E(a)$.
Thus, we may assume that $p(T)$ is diagonal.

Since $\widetilde{\operatorname{U}(n)}$ is compact, its exponential map is
surjective. Since the Lie algebra of the diagonal matrices in
$\operatorname{U}(n)$ is generated by $iE_{pp}$, $p=1,\dots,n$,
where $E_{pp}$ is the diagonal elementary matrix which has one
at the $p^{\mathrm{th}}$ position and zero everywhere else, we may write
$T=\exp(it_1 E_{11} + \cdots + it_n E_{nn})
  =\exp(it_1 E_{11})\cdots\exp(it_n E_{nn})$
for some $t_1, \dots, t_n\in\R$.

Since $d\omega(iE_{pp})=-iH_p/2$, where
$H_p=-\frac{\partial^2}{\partial x_p^2}+x_p^2$, $p=1,2,\dots,n$,
it follows that $\omega(T)=e^{-it_1 H_1/2}\cdots e^{-it_n H_n/2}$, and
in particular $\omega(T)\Phi_\alpha=\omega_\alpha\Phi_\alpha$
where $\abs{\omega_\alpha}=1$, $\alpha\in(\N\cup\{0\})^n$.


Assume $\psi\in E(\tanh2\gamma)$ and $\delta<\gamma$.  Choose
$\delta'\in(\delta,\gamma)$ and put $R=\frac{\delta}{\delta'}$.
Then $R\in (0,1)$.  The hypothesis and
Theorem \ref{T:crude-estimate} imply that
\begin{equation}\label{E:initialdecay}
\<\psi, \Phi_{\alpha} \> = O\(e^{-\delta'\abs{\alpha}}\).
\end{equation}
If we write 
\begin{equation*}
\psi(x) = \sum_{\alpha\in(\N\cup\{0\})^n}
\<\psi,\Phi_{\alpha}\>\Phi_{\alpha}(x),
\end{equation*}
then
$$
(\omega(T)\psi)(x) = \sum_{\alpha\in(\N\cup\{0\})^n} \omega_\alpha
\<\psi,\Phi_{\alpha}\>\Phi_{\alpha}(x),
$$
and
$$
\widehat{(\omega(T)\psi)}(x)
 = \sum_{\alpha\in(\N\cup\{0\})^n} (-i)^{\abs{\alpha}}\omega_\alpha
   \<\psi,\Phi_{\alpha}\>\Phi_{\alpha}(x).
$$

By equation (\ref{E:initialdecay}), the Cauchy-Schwarz inequality,
and Mehler's formula
\begin{equation*}
\begin{aligned}
\abs{(\omega(T)\psi)(x)}
\le&\; C \sum_{\alpha\in(\N\cup\{0\})^n}
e^{-\delta'\abs{\alpha}} \abs{\Phi_{\alpha}(x)}\\
\le&\; C \(\sum_{\alpha\in(\N\cup\{0\})^n}
e^{-2\delta'(1-R)\abs{\alpha}}\)^{1/2} 
\(\sum_{\alpha\in(\N\cup\{0\})^n}e^{-2\delta\abs{\alpha}}
\abs{\Phi_{\alpha}(x)}^2\)^{1/2}\\
=&\; O(e^{-\frac{\tanh\delta}{2}\abs{x}^2}).
\end{aligned}
\end{equation*}
Similarly,
\begin{equation*}
\abs{\widehat{(\omega(T)\psi)}(x)}=O(e^{-\frac{\tanh\delta}{2}\abs{x}^2}).
\end{equation*}

Therefore $\omega(T)\psi\in E(\tanh\delta)$.
\end{proof}

\begin{rem}
Let $n=2$. Recall that the partial Fourier transform of $f$ in the first
variable, $\mathcal{F}_1$, is given by
\begin{equation*}
\mathcal{F}_1(f)(\xi_1,\xi_2)=
(2\pi)^{-1/2} \int_{\R} e^{-i\xi_1\cdot x_1} f(x_1,\xi_2) \, dx_1.
\end{equation*}
Since
$
\mathcal{F}_1=e^{i\pi/4}\omega\(
\begin{bmatrix}
-i      & 0\\
0      & 1\\
\end{bmatrix}\)
$,
the following is an immediate corollary to Theorem \ref{T:confinement}.
\begin{cor}
If $\psi\in E(\tanh 2\gamma)$
and $\delta<\gamma$ then $\mathcal{F}_1(\psi)\in E(\tanh \delta)$.
\end{cor}
\end{rem}
We wonder if the following stronger statement is true.
\begin{ques}
Is it true that if $\psi\in E(\tanh 2\gamma)$, then
$\mathcal{F}_1(\psi)\in E(\tanh \gamma)?$
\end{ques}
More generally,
\begin{ques}
Is it true that if $\psi\in E(\tanh 2\gamma)$ then for all
$T\in\widetilde{\operatorname{U}(n)}$, we have
\begin{equation*}
\omega(T)\psi \in E(\tanh \gamma)?
\end{equation*}
\end{ques}

\section*{Appendix A}\label{A:parabola}
\renewcommand{\thesection}{A}
\setcounter{thm}{0}

We prove Lemma \ref{T:parabola-bound} in this section.

\begin{lem}\label{L:convexity}
Suppose $\p,a,b\in\R$ and $0<b-a<\pi/\rho$,
$f \in C([a,b]) \cap C^2((a,b))$, and
$f'' + \rho^2 f \ge 0$ on $(a,b)$.  If $f(a), f(b) \le 0$
then $f(x) \le 0$ for all $x \in [a,b]$.
\end{lem}

\begin{proof}
Define $u:(a,b) \times \R \to \R$ by $u(x,y) = f(x) \cosh{(\rho y)}$.  Since
\begin{equation*}
\Delta u = (f'' + \rho^2 f)\cosh{(\rho y)} \ge 0,
\end{equation*}
$u$ is subharmonic.
Let $\e>0$ and choose $\p' \in (\p, \pi/(b-a))$.  Put $c=(a+b-\pi/\p')/2$.
Then $c<a<b<c+\pi/\p'$.  Put
\begin{equation*}
u_{\e}(x,y) = u(x,y) - \e \sin(\p'(x-c)) \cosh(\p'y).
\end{equation*}
Then $\Delta u_{\e} = \Delta u$, so $u_{\e}$ is subharmonic.
Also $u_{\e}(a,y) \le 0$ and $u_{\e}(b,y) \le 0$ for all $y\in\R$.
If $L$ is chosen large enough, then
$u_{\e}(x,\pm L) \le 0$ for all $x \in [a,b]$.
Therefore $u_{\e}\le 0$ on $\partial R$ where $R = [a,b] \x [-L,L]$.
By the maximum principle, it follows that $u_{\e} \le 0$ on $R$.
Therefore $f(x) -  \e \sin(\p'(x-c)) \le 0$ for all $x\in [a,b]$.
Since $\e>0$ is arbitrary, it follows that $f(x)\le 0$ on $[a,b]$.
\end{proof}

\begin{lem}\label{L:concavity}
Suppose $\p,a,b\in\R$ and $0<b-a<\pi/\rho$,
$f \in C([a,b]) \cap C^2((a,b))$, and
$f'' + \rho^2 f \le 0$ on $(a,b)$.  If $f(a), f(b) \ge 0$
then $f(x) \ge 0$ for all $x \in [a,b]$.
\end{lem}

\begin{proof}
Replace $f$ by $-f$ in Lemma \ref{L:convexity}
\end{proof}

\begin{lem}\label{L:left-support}
Suppose $\p,a,b\in\R$ and $0<b-a \le \pi/\rho$,
$f \in C^1([a,b]) \cap C^2((a,b))$, and
$f'' + \rho^2 f \ge 0$ on $(a,b)$.  If $f(a)=0$ and $f'(a)\ge 0$
then $f(x) \ge 0$ for all $x \in [a,b]$.
\end{lem}

\begin{proof}
Suppose that $f(d)<0$ for some $d\in [a,b]$.  Since $f$ is continuous
at $d$, there exists $c\in (a,d)$ such that $f(c)<0$.  Then
$0<c-a<\pi/\p$.  Define
\begin{equation*}
L(x)=f(c)(x-a)/(c-a).
\end{equation*}
Then $L''+\p^2L < 0$ on $(a,c)$.
Put $g=f-L$.  Then $g''+\p^2g\ge 0$ on $(a,c)$, and
$g(a)=g(c)=0$.  Therefore, by Lemma \ref{L:convexity},
$g\le 0$ on $[a,c]$, i.e. $f\le L$ on $[a,c]$.
Therefore,
\begin{equation*}
f'(a)=\lim_{h\to 0+} \frac{f(a+h)}{h}
   \le\lim_{h\to 0+} \frac{L(a+h)}{h}
     =f(c)/(c-a) < 0.
\qedhere
\end{equation*}
\end{proof}

\begin{lem}\label{L:right-support}
Suppose $\p,a,b\in\R$ and $0<b-a\le\pi/\rho$,
$f \in C^1([a,b]) \cap C^2((a,b))$, and
$f'' + \rho^2 f \ge 0$ on $(a,b)$.  If $f(b)=0$ and $f'(b)\le 0$
then $f(x) \ge 0$ for all $x \in [a,b]$.
\end{lem}

\begin{proof}
Suppose that $f(d)<0$ for some $d\in [a,b]$.  Since $f$
is continuous at $d$, there exists
$c\in (d,b)$ such that $f(c)<0$.  Then $0<b-c<\pi/\p$.  Define
\begin{equation*}
L(x)=f(c)(x-b)/(c-b).
\end{equation*}
Then $L''+\p^2L < 0$ on $(c,b)$.
Put $g=f-L$.  Then $g''+\p^2g\ge 0$ on $(c,b)$, and
$g(b)=g(c)=0$.  Therefore, by Lemma \ref{L:convexity},
$g\le 0$ on $[c,b]$, i.e. $f\le L$ on $[c,b]$.
Therefore,
\begin{equation*}
f'(b)=\lim_{h\to 0-} \frac{f(b+h)}{h}
   \ge\lim_{h\to 0-} \frac{L(b+h)}{h}
     =f(c)/(c-b) > 0.
\qedhere
\end{equation*}
\end{proof}

We will prove the result for $x\in [0,\pi/2]$.  The full result follows
by symmetry.

Under the hypothesis,
$\alpha\in (0,4/\pi^2]$ and $c=(\pi^2/2)\alpha-(\pi^4/16)\alpha^2$.
Observe that
\begin{equation*}
(\pi^2-4)\alpha-(\pi^4/8)\alpha^2
= \alpha(\pi^2-4-\pi^4\alpha/8)
> 0, \qquad \alpha\in (0,4/\pi^2].
\end{equation*}
Define
\begin{equation*}
f(x)=c/2-2\alpha x^2 + \alpha^2x^4 - (c/2)\cos(2x).
\end{equation*}
Then
\begin{equation*}
\begin{aligned}
(f''+4f)(x)
=&\; 4\alpha^2x^4+(12\alpha^2-8\alpha)x^2+(2c-4\alpha)\\
=&\; 4\alpha^2x^4+(12\alpha^2-8\alpha)x^2+((\pi^2-4)\alpha-(\pi^4/8)\alpha^2).
\end{aligned}
\end{equation*}
Since $(f''+4f)$ is a quadratic polynomial in $x^2$,
$4\alpha^2>0$, and $(\pi^2-4)\alpha-(\pi^4/8)\alpha^2>0$,
one of the following cases must occur:

\begin{enumerate}
\item\label{convex} $(f''+4f)>0$ on $[0, \pi/2]$,

\item\label{convex-flat-convex}
there exists $a\in (0,\pi/2]$ such that $(f''+4f)>0$ on
$[0, \pi/2]\setminus\{a\}$ and $(f''+4f)(a)=0$,

\item\label{convex-concave}
there exists $a\in (0,\pi/2]$ such that $(f''+4f)>0$
on $[0,a)$ and $(f''+4f)<0$ on $(a,\pi/2]$, or

\item\label{convex-concave-convex}
there exist $a < b\in (0,\pi/2]$ such that $(f''+4f)>0$
on $[0,a)$ and $(b,\pi/2]$ and $(f''+4f)<0$ on $(a,b)$.

\end{enumerate}

In case (\ref{convex}), since $f(0)=0$ and $f'(0)=0$, we must have
$f(x)\ge 0$ on $[0,\pi/2]$ by Lemma \ref{L:left-support}.

In case (\ref{convex-flat-convex}), since $f(0)=0$ and $f'(0)=0$, we must have
$f(x)\ge 0$ on $[0,a]$ by Lemma \ref{L:left-support}, and
since $f(\pi/2)=0$ and
\begin{equation*}
f'(\pi/2) = \alpha(\pi^3\alpha/2-2\pi) \le 0,
\end{equation*}
we must have
$f(x)\ge 0$ on $[a,\pi/2]$ by Lemma \ref{L:right-support},
whence $f(x)\ge 0$ on $[0,\pi/2]$.

In case (\ref{convex-concave}), since $f(0)=0$ and $f'(0)=0$, we must have
$f(x)\ge 0$ on $[0,a]$ by Lemma \ref{L:left-support}, and
since $f(a)\ge 0$ and $f(\pi/2)\ge 0$, we must
have $f(x)\ge 0$ on $[a,\pi/2]$ by Lemma \ref{L:concavity},
whence $f(x)\ge 0$ on $[0,\pi/2]$.

In case (\ref{convex-concave-convex}), since $f(0)=0$ and
$f'(0)=0$, we must have
$f(x)\ge 0$ on $[0,a]$ by Lemma \ref{L:left-support},
since $f(\pi/2)=0$ and $f'(\pi/2) \le 0$, we must have
$f(x)\ge 0$ on $[b,\pi/2]$ by Lemma \ref{L:right-support}, and
since $f(a)\ge 0$ and $f(b)\ge 0$, we must have
$f(x)\ge 0$ on $[a,b]$ by Lemma \ref{L:concavity},
whence $f(x)\ge 0$ on $[0,\pi/2]$.

We conclude that in all cases, $f(x)\ge 0$ on $[0,\pi/2]$.
It follows that
\begin{equation*}
(c/2)\cos(2x) \le c/2-2\alpha x^2 + \alpha^2 x^4,  x\in [0,\pi/2].
\end{equation*}
Therefore 
\begin{equation*}
1-c\sin^2(x) = (1-c/2) + (c/2)\cos(2x) \le (1-\alpha x^2)^2,
\qquad x\in [0,\pi/2],
\end{equation*}
and hence
\begin{equation*}
\sqrt{1-c\sin^2(x)} \le 1-\alpha x^2,
\qquad x\in [0,\pi/2].
\qedhere
\end{equation*}

\section*{Appendix B}
\renewcommand{\thesection}{B}
\setcounter{thm}{0}

Here, we prove some results about the extrinsic geometry of the quadric
which are used in Section \ref{S:hermite}.

For $n=1, 2, \dots$, let
$S^{2n-1}=\{(w_1, \dots, w_n) \in \C^{n-1} \st \abs{w_1}^2+\cdots+\abs{w_n}^2=1\}$.
Observe that $S^1$ is a group under multiplication of complex numbers, and
acts isometrically on $S^{2n-1}$ by multiplication of each coordinate.  The
quotient 
under this action is the complex projective space $\C P^{n-1}$, and the
quotient map $\Pi$ is a principal $S^1$-bundle.  If $w\in S^{2n-1}$, and
$X\in T_{[w]}\C P^{n-1}$, there exists a unique lift
$\mathcal{L}_w(X)\in T_w S^{2n-1}$
such that $\mathcal{L}_w(X)$ is orthogonal to $T_w(\Pi^{-1}([w]))$ and
$D\Pi(\mathcal{L}_w(X))=X$.

\begin{lem}
If $a\in S^1$, $w\in S^{2n-1}$, and $X\in T_{[w]}\C P^{n-1}$, then
\begin{equation*}
\mathcal{L}_{aw}(X)=a\mathcal{L}_w(X)
\end{equation*}
\end{lem}

\begin{proof}
The orthogonal complement of $T_w(\Pi^{-1}([w]))$
in $T_wS^{2n-1}$ is $\{w'\in\C^n\st w'\cdot\bar{w}=0\}$, which
depends only on $[w]$, and is
a complex subspace of $\C^n$.  Therefore, if $w'$ is orthogonal
to $T_w(\Pi^{-1}([w]))$ in $T_wS^{2n-1}$, then $aw'$ is orthogonal
to $T_{aw}(\Pi^{-1}([w]))$.  Let $M_a$ be the multiplication by
$a$ map on $\C^n$.  Since $\Pi$ is $S^1$ equivariant:
$\Pi\circ M_a = \Pi$,
it follows from the chain rule
that $(D\Pi)\circ M_a = (D\Pi)\circ (DM_a) = D\Pi$.  Therefore
$D\Pi(a\mathcal{L}_w(X))=D\Pi(\mathcal{L}_w(X))=X$.
The result follows by uniqueness of lifts.
\end{proof}

If $X, Y\in T_L\C P^{n-1}$, the quantity
$\mathcal{L}_w(X)\cdot\bar{\mathcal{L}_w(Y)}$ is independent of $w\in L$
and we define
$\<X,Y\> = \Re (\mathcal{L}_w(X)\cdot\bar{\mathcal{L}_w(Y)})$ for
some $w\in L$.
Then $\<\cdot,\cdot\>$ is a Riemannian metric on $\C P^{n-1}$ and
$\Pi$ is a Riemannian submersion.  Moreover, the ordinary metric
corresponding to $\<\cdot,\cdot\>$ is given by
$d([w], [w'])=\abs{w\cdot\bar{w'}}$ (note that this is
well defined).

Observe that if $A\in \operatorname{U}(n)$, $w, w'\in S^{2n-1}$, and
$[w]=[w']$ then
$[Aw]=[Aw']$; thus $\operatorname{U}(n)$ also acts isometrically on
$\C P^{n-1}$ in such a way that
$\Pi$ is $\operatorname{U}(n)$-equivariant.  In particular all this is true
also for the subgroup $\operatorname{O}(n,\R)$ (see the discussion
before Lemma \ref{L:reduction-to-two} for a description of this subgroup).

Let $\tilde{Q}=\{w\in S^{2n-1} \st w^2=0\}$, and $Q=[\tilde{Q}]$.  Then
$Q$ is a smooth complex-hypersurface in $\C P^{n-1}$.  By definition
$\tilde{Q}$ is $\operatorname{O}(n,\R)$-invariant, and hence the
same is true of $Q$.

We will use the notation $(w_1, \dots, w_n)^\mathrm{t}$ to denote the
transpose of the vector $(w_1, \dots, w_n)$, i.e., the column vector
with components $w_1, w_2, \dots, w_n$.  As an element of $\C^n$,
it is identical to $(w_1, \dots, w_n)$, but is typographically convenient
because we prefer matrices to act on the left.

Given $z\in\C$, let
\begin{equation*}
\Theta(z)=\(\frac{1}{\sqrt{1+\abs{z}^2}}, \frac{z}{\sqrt{1+\abs{z}^2}},
             0, \dots, 0\)^\mathrm{t} \in \C^n.
\end{equation*}

\begin{lem}
The action of $\operatorname{O}(n,\R)$ on $\tilde{Q}$ is transitive.
\end{lem}

\begin{proof}
Let $[w]\in Q$.  By Lemma \ref{L:reduction-to-two}, there exists
$A\in\operatorname{O}(n,\R)$ such that $(Aw)_j=0$ for $j>2$.  Since
$(Aw)_1^2+(Aw)_2^2=0$, it follows that $(Aw)_2=\pm i (Aw)_1$, and hence
\begin{equation*}
Aw \in\{\Theta(\pm i)\}
\end{equation*}
Observe that if
\begin{equation*}
R=
\begin{bmatrix}
1      & 0       & 0      & \dots  & 0\\
0      & -1      & 0      & \dots  & 0\\
0      & 0       & 1      & \dots  & 0\\
\vdots & \vdots  & \vdots & \ddots & \vdots\\
0      & 0       & 0      & \dots  & 1\\
\end{bmatrix},
\end{equation*}
then $R\in\operatorname{O}(n,\R)$ and
\begin{equation*}
R\Theta(-i)=\Theta(i),
\end{equation*}
so at least one of the elements $A, RA\in\operatorname{O}(n,\R)$ maps
$w$ to $\Theta(i)$.
\end{proof}

Observe that if $n>2$, then the action of $\operatorname{SO}(n,\R)$
on $\tilde{Q}$ is transitive (a slightly different choice of $R$ is
required in the last step of the proof above).

\begin{cor}\label{C:transitive}
The action of $\operatorname{O}(n,\R)$ on $Q$ is transitive.
\end{cor}

Let $\nu$ denote the normal bundle of $Q$.
We regard (using the Fubini-Study metric) $\nu$
as a sub-bundle of the tangent bundle of $\C P^{n-1}$ restricted to $Q$.

\begin{lem}\label{L:normal-to-quadric}
$\mathcal{L}_{\Theta(i)}{\nu_{[\Theta(i)]}}
=\{(w_1, -iw_1, 0, \dots, 0) \st w_1 \in \C\}$.
\end{lem}

\begin{proof}
Observe that
\begin{equation*}
\tilde{Q}=\{u+iv \st u,v\in\R^n,\, \norm{u}^2=\norm{v}^2=1/2,\,
u\cdot v=0\}.
\end{equation*}

If $w=u+iv$ where $u,v\in\R^n$, then $w$ corresponds to the vector
$(u_1, v_1, u_2, v_2, \dots, u_n, v_n)$ under the identification
of $\C^n$ with $\R^{2n}$.
Therefore,
\begin{equation*}
T_w\tilde{Q}
=\{
(u_1, 0, u_2, 0, \dots, u_n, 0),
(0, v_1, 0, v_2, \dots, 0, v_n),
(v_1, u_1, v_2, u_2, \dots, v_n, u_n)
\}^\perp.
\end{equation*}
In particular,
\begin{equation*}
T_{\Theta(i)} \tilde{Q}
=\{
(1/\sqrt{2}, 0, \dots, 0),
(0, 0, 0, 1/\sqrt{2}, 0 \dots, 0),
(0, 1/\sqrt{2}, 1/\sqrt{2}, 0, \dots, 0)
\}^\perp
\end{equation*}
Also,
$T_{\Theta(i)}\Pi^{-1}([\Theta(i)])
 =\operatorname{span}\{(0,1/\sqrt{2},-1/\sqrt{2}, 0, \dots, 0)\}$.
Therefore $X \in T_{[\Theta(i)]}Q$ iff $\mathcal{L}_{\Theta(i)}(X)$ is
orthogonal to
the vectors $(1,0,\dots, 0)$, $(0,0,0,1,0,\dots,0)$, $(0,1,1,0,\dots,0)$
and $(0,1,-1,0,\dots,0)$ in $\R^{2n}$, i.e., iff
$\mathcal{L}_{\Theta(i)}(X)$ is of the form $(0,0,w_3, \dots, w_n)\in\C^n$.

Therefore $Y\in \nu_{[\Theta(i)]}$ iff
$Y$ is orthogonal to $T_{[\Theta(i)]}Q$ iff 
$\mathcal{L}_{\Theta(i)}(Y)$ is orthogonal to
$\mathcal{L}_{\Theta(i)}(T_{[\Theta(i)]}Q)$ iff
$\mathcal{L}_{\Theta(i)}(Y)$ is of the form $(w_1,w_2,0,\dots,0)\in\C^n$.
However, by definition, $\mathcal{L}_{\Theta(i)}(Y)$ is orthogonal to
$(1,0,0,1,0,\dots 0)$ and $(0,1,-1,0,\dots,0) \in \R^{2n}$.  Therefore
$v_2=-u_1$ and $u_2=v_1$, i.e., $w_2=-iw_1$.
\end{proof}

\begin{lem}\label{L:normal-to-quadric-2}
$\mathcal{L}_{\Theta(-i)}{\nu_{[\Theta(-i)]}}
=\{(w_1, iw_1, 0, \dots, 0) \st w_1 \in \C\}$.
\end{lem}

The proof is similar to the proof of Lemma \ref{L:normal-to-quadric},
and is omitted.

Recall (see \cite[Proposition 3.32]{besse} that if $X\in T_L\C P^{n-1}$, then
\begin{equation*}
\exp_L(X)=
\begin{cases}
[\cos(\norm{X}) w + \sin(\norm{X}) \mathcal{L}_w(X/\norm{X})],
   & X\ne 0,\\
L, & X=0,
\end{cases}
\end{equation*}
for some $w\in L$ (it is independent of the choice of $w$).

\begin{lem}\label{L:exp-theta-i}
$\exp(\nu_{[\Theta(i)]})=\C P^1$
\end{lem}

\begin{proof}
If $X\in\nu_{[\Theta(i)]}\setminus\{0\}$, then by 
Lemma \ref{L:normal-to-quadric}, there exists
$w_1\in\C\setminus\{0\}$ such that
$\mathcal{L}_{\Theta(i)}(X)=(w_1, -iw_1, 0,\dots,0)$.
Note that $\norm{X}=\sqrt{2}\abs{w_1}$.
Therefore
\begin{equation*}
\begin{aligned}
\exp_{[\Theta(i)]}(X)
=&\; [\cos(\norm{X}) \Theta(i)
      + \sin(\norm{X}) \mathcal{L}_{\Theta(i)}(X/\norm{X})]\\
=&\; [(\cos(t)+(w_1\sin(t)/\abs{w_1},
      i(\cos(t)-(w_1\sin(t)/\abs{w_1})),
      0,\dots,0)/\sqrt{2}]
\end{aligned}
\end{equation*}
where $t=\norm{X}$.  This proves the first inclusion.

To prove the other inclusion, 
let $z_1,z_2\in\C$ and suppose $\abs{z_1}^2+\abs{z_2}^2=1$.

If $z_2=iz_1$, take $X=0$.  Then
$\exp_{[\Theta(i)]}(X)=[\Theta(i)]=[(z_1, z_2, 0,\dots,0)]$.

If $z_2=-iz_1$, take $X$ to be any vector of length $\pi/2$.
Then $\mathcal{L}_{\Theta(i)}(X)=(w_1, -iw_1, 0,\dots,0)$ where
$\abs{w_1}=\pi/(2\sqrt{2})$.
Therefore
$\exp_{[\Theta(i)]}(X)=[2(w_1, -iw_1, 0,\dots,0)/\pi]
 =[(z_1, z_2, 0,\dots,0)]$.

If $z_2\ne\pm iz_1$,
put
$t=d((z_1, z_2, 0, \dots, 0), \Theta(i))
  =\cos^{-1}\(\frac{\abs{z_1-iz_2}}{\sqrt{2}}\)$
and
$w_1=\frac{t}{\sqrt{2}}
     \frac{(z_1+iz_2)/\abs{z_1+iz_2}}{(z_1-iz_2)/\abs{z_1-iz_2}}$.
Then, by Lemma \ref{L:normal-to-quadric}, there exists $X\in\nu_{[\Theta(i)]}$
such that $\mathcal{L}_{\Theta(i)}(X)=(w_1, -iw_1, 0,\dots,0)$.  Therefore
\begin{equation*}
\begin{aligned}
\exp_{[\Theta(i)]}(X)
=&\; [(\cos(t)+w_1\sin(t)/\abs{w_1}, i(\cos(t)-w_1\sin(t)/\abs{w_1}),
      0,\dots,0)/\sqrt{2}]\\
=&\; \[\(
\begin{gathered}
\frac{\abs{z_1-iz_2}}{\sqrt{2}}
+ \frac{(z_1+iz_2)/\abs{z_1+iz_2}}{(z_1-iz_2)/\abs{z_1-iz_2}}
  \(\frac{\abs{z_1+iz_2}}{\sqrt{2}}\),\\
  i\(\frac{\abs{z_1-iz_2}}{\sqrt{2}}
     - \frac{(z_1+iz_2)/\abs{z_1+iz_2}}{(z_1-iz_2)/\abs{z_1-iz_2}}
       \(\frac{\abs{z_1+iz_2}}{\sqrt{2}}\)\),\\
0,\dots,0
\end{gathered}\)\]\\
=&\; [(z_1,z_2,0,\dots,0)].
\qedhere
\end{aligned}
\end{equation*}
\end{proof}

\begin{cor}\label{C:unique-geodesic}
If $z_1,z_2\in\C$ and $\abs{z_1}^2+\abs{z_2}^2=1$ then there exists a unique
geodesic of $\C P^{n-1}$ through $[(z_1,z_2,0,\dots,0)]$ which lies in
$\C P^1$,
and meets $Q$ orthogonally at $\Theta(i)$.
\end{cor}

\begin{lem}\label{L:exp-theta-(-i)}
$\exp(\nu_{[\Theta(-i)]})=\C P^1$
\end{lem}

The proof is similar to that of Lemma \ref{L:exp-theta-i} and is omitted.

\begin{cor}
Every geodesic which intersects $Q$ orthogonally at $\Theta(i)$ meets
$Q$ at exactly one other point, namely $\Theta(-i)$, and its intersection
there is orthogonal.
\end{cor}

\begin{proof}
This follows from Lemmas \ref{L:exp-theta-i} and \ref{L:exp-theta-(-i)}
and the fact that $\C P^1 \cap Q = \{\Theta(\pm i)\}$.




\end{proof}

\begin{cor}
Every geodesic which meets $Q$ orthogonally at one point meets $Q$
at exactly one other point, and the intersection there is also
orthogonal.  Moreover the distance between the two points of
intersection is $\pi/2$.
\end{cor}

\begin{proof}
Suppose $\gamma$ meets $Q$ orthogonally at $w$.  By
Lemma \ref{L:reduction-to-two}, there exists $A\in\operatorname{O}(n,\R)$
such that that $Aw=\Theta(i)$.  Since $A$ is an isometry,
$A\gamma$ is a geodesic which meets $Q$ orthogonally at
$\Theta(i)$.  Therefore $A\gamma$ meets $Q$ at exactly one
other point, namely $\Theta(-i)$, and the intersection there
is orthogonal.  Therefore $\gamma$ meets $Q$ at exactly one
other point, namely $A^{-1}\Theta(-i)$ and the intersection
there is orthogonal.  Moreover,
\begin{equation*}
d([w], [A^{-1}\Theta(-i)])=d([\Theta(i)], [\Theta(-i)])
=\pi/2.
\qedhere
\end{equation*}
\end{proof}

\begin{lem}\label{L:focal-set-of-Q}
$
\{z\in\C^n \st d([z],Q)=\pi/4\}
=\{z\in\C^n \st \text{$\{\Re z, \Im z\}$ is linearly dependent}\}
$
\end{lem}

\begin{proof}
Let $z\in\C^n$.  Suppose $d([z],Q)=\pi/4$.  Let
$[w]\in Q$ be such that $d([z],[w])=\pi/4$.  Let
$\gamma$ be a minimal geodesic from $[z]$ to $[w]$.  Then
$\gamma$ meets $Q$ orthogonally at $[w]$.  Let $A\in\operatorname{O}(n,\R)$
be such that $Aw=\Theta(i)$.  Then $A\gamma$ meets
$Q$ orthogonally at $[\Theta(i)]$.  Therefore, by
Corollary \ref{C:unique-geodesic}, $A\gamma$ lies in $\C P^1$.
Therefore $Az=(z_1, z_2, 0, \dots, 0)$ for some $z_1,z_2\in \C$ and
\begin{equation*}
\sqrt{1-2\Im(z_1\bar{z_2})}
=\abs{z_1-iz_2}=\sqrt{2}\cos(d([Az], [\Theta(i)]))
=\sqrt{2}\cos(\pi/4)=1.
\end{equation*}
Therefore $z_1\bar{z_2}\in\R$.  Therefore $\{z_1,z_2\}$ is linearly
dependent (over $\R$).  Therefore $\{\Re Az, \Im Az\}$ is linearly
dependent.  Therefore $\{\Re z, \Im z\}$ is linearly
dependent.

Suppose $\{\Re z, \Im z\}$ is linearly dependent.  Then there exists
$A\in\operatorname{O}(n,\R)$ and $z_1\in\C$, $\abs{z_1}=1$, such that
$Az=(z_1, 0, \dots, 0)$.  Therefore
\begin{equation*}
\cos(d([z],Q))=\cos(d([Az],Q))=
\cos(d([z],\{\Theta(\pm i)\}))=\abs{z_1}/\sqrt{2}=1/\sqrt{2}
\end{equation*}
Therefore $d([z],Q)=\pi/4$.
\end{proof}

\begin{lem}\label{L:ld}
If the point $[(z_1,z_2,0,\dots,0)]$ lies on a geodesic which does not lie in
$\C P^1$
but meets $Q$ orthogonally, then $\{z_1,z_2\}$ is linearly dependent over
$\R$.
\end{lem}

\begin{proof}
Let $\tilde\gamma$ be a geodesic which meets $Q$ orthogonally,
passes through $[(z_1,z_2,0,\dots,0)]$ and does
not lie in $\C P^1$.
Let $[\tilde w]$ be a point where
$\tilde\gamma$ meets $Q$.
There exists $k>2$ such that $\tilde w_k\ne 0$ (because $\C P^1$
is totally geodesic).

Let $\gamma$ be the geodesic through $[(z_1,z_2,0,\dots,0)]$
which meets $Q$ orthogonally at $\Theta(i)$
(see Corollary \ref{C:unique-geodesic}).
%
By Corollary \ref{C:transitive} there exists $A\in\operatorname{O}(n,\R)$
such that $[A\Theta(i)] = [\tilde w]$.  If we write $A=(a_{ij})$, then
at least one of $a_{1k}$ and $a_{2k}$ is nonzero (since $\tilde w_k\ne 0$).
Since $A^{-1}\tilde\gamma$
is a geodesic which meets $Q$ orthogonally at $\Theta(i)$, it follows from
Corollary \ref{C:unique-geodesic} that
$A^{-1}\tilde\gamma$ lies in $\C P^1$,
and hence $[A^{-1}(z_1,z_2,0,\dots,0)] \in \C P^1$,
i.e., there exist $w_1', w_2'\in\C$ such that
$[(z_1, z_2, 0, \dots, 0)]=[A(w_1', w_2', 0, \dots, 0)]$.
Therefore $a_{k1}w_1'+a_{k2}w_2'=0$.  Therefore $\{w_1', w_2'\}$ is
linearly dependent over $\R$.  Therefore
$\{z_1, z_2\}=\{a_{11}w_1'+a_{12}w_2', a_{21}w_1' + a_{22}w_2'\}$
is also linearly dependent over $\R$.
\end{proof}

\begin{cor}\label{C:point-on-distinct-geodesics}
If a point $[z]$ lies on two distinct geodesics which meet $Q$ orthogonally,
then $\Re z$ and $\Im z$ are linearly dependent (over $\R$).
\end{cor}

\begin{proof}
Suppose $\gamma$ and $\tilde\gamma$ are geodesics in $\C P^{n-1}$ which
pass through $[z]$ and intersect $Q$ orthogonally at $[w]$ and $[\tilde w]$.
There exists $A\in\operatorname{O}(n,\R)$ such that $Aw=\Theta(i)$.
Also since $A\gamma$ intersects $Q$ orthogonally at $\Theta(i)$, it follows
that $A\gamma$ lies in $\C P^1$.
Since $Az$ lies on the distinct geodesics $A\gamma$ and $A\tilde\gamma$,
it follows that $Az=(z_1, z_2, 0, \dots, 0)$ where $\{z_1, z_2\}$
is linearly dependent over $\R$.  Therefore (by the row-rank column rank
theorem), the vectors
$\Re (z_1, z_2, 0, \dots, 0)$ and $\Im (z_1, z_2, 0, \dots, 0)$ are
linearly dependent.  Therefore the vectors
$\Re z = A^{-1}(\Re (z_1, z_2, 0, \dots, 0))$ and
$\Im z = A^{-1}(\Re (z_1, z_2, 0, \dots, 0))$
are linearly dependent.
\end{proof}

\begin{cor}\label{C:focal-set-of-Q}
If $[z]$ has more than one closest point on $Q$ then $\Re z$ and
$\Im z$ are linearly dependent.
\end{cor}

\begin{proof}
Suppose $[w]$ and $[\tilde w]$ are distinct closest points to $[z]$ on $Q$.
Let $\gamma$ and $\tilde\gamma$ be geodesics through $[w]$ and $[z]$,
and through $[\tilde w]$ and $[z]$.  Note that $\gamma$ and $\tilde \gamma$
meet $Q$ orthogonally.

Case 1. $\tilde\gamma=\gamma$.  Then $Q\cap \gamma =\{[w], [\tilde w]\}$
and
$d([w],[\tilde w])=d([\Theta(i)], [\Theta(-i)])=\pi/2$.
Therefore, by the triangle inequality $d([w],[z])\ge \pi/4$.
However, $\gamma$ is a path from $[w]$ to $[z]$ whose length is $\pi/4$.
Therefore $d([w],[z])=\pi/4$.
Therefore $\Re z$ and $\Im z$ are linearly dependent.


Case 2. $\tilde\gamma\ne\gamma$.  The result follows from 
Corollary \ref{C:point-on-distinct-geodesics}
\end{proof}

\begin{cor}\label{C:tubular-of-Q}
The map $\exp_\nu: \{Y\in\nu\st \norm{Y}<\pi/4\}\to \C P^{n-1}$ is a
diffeomorphism onto its image, and
$\C P^{n-1} \setminus \exp_\nu\(\{Y\in\nu\st \norm{Y}<\pi/4\}\)$ has
measure zero.
\end{cor}

\begin{proof}
This follows from Lemma \ref{L:focal-set-of-Q} and
Corollary \ref{C:focal-set-of-Q}
\end{proof}


\providecommand{\bysame}{\leavevmode\hbox to3em{\hrulefill}\thinspace}
\providecommand{\MR}{\relax\ifhmode\unskip\space\fi MR }
\providecommand{\MRhref}[2]{%
  \href{http://www.ams.org/mathscinet-getitem?mr=#1}{#2}
}
\providecommand{\href}[2]{#2}

\end{document}